\documentclass[11pt,a4paper]{article}

\usepackage{amsmath,amssymb,amsthm,mathtools,mathrsfs,array}
\usepackage{enumitem}
\usepackage{geometry}
\usepackage{microtype}
\usepackage{cite}
\usepackage{xcolor}
\usepackage{hyperref}
\usepackage{aliascnt}
\usepackage[nameinlink,noabbrev]{cleveref}
\usepackage{bookmark}

\hypersetup{
    colorlinks=true,
    linkcolor=blue,
    citecolor=blue,
    urlcolor=blue,
    pdftitle={Monotone Subhomogeneous Iterations and Spectral Thresholds for Homogeneous Nonlocal Operators},
    pdfauthor={}
}
\setlist{itemsep=3pt,leftmargin=2.4em,topsep=.5\baselineskip}
\allowdisplaybreaks
\numberwithin{equation}{section}

\newcommand{\R}{\mathbb{R}}
\newtheorem{theorem}{Theorem}[section]

\newtheorem{proposition}{Proposition}[section]

\newtheorem{lemma}{Lemma}[section]

\newtheorem{corollary}{Corollary}[section]

\newtheorem{definition}{Definition}[section]

\newtheorem{example}{Example}[section]

\newtheorem{remark}{Remark}[section]

\crefname{theorem}{Theorem}{Theorems}
\Crefname{theorem}{Theorem}{Theorems}
\crefname{proposition}{Proposition}{Propositions}
\Crefname{proposition}{Proposition}{Propositions}
\crefname{lemma}{Lemma}{Lemmas}
\Crefname{lemma}{Lemma}{Lemmas}
\crefname{corollary}{Corollary}{Corollaries}
\Crefname{corollary}{Corollary}{Corollaries}
\crefname{definition}{Definition}{Definitions}
\Crefname{definition}{Definition}{Definitions}
\crefname{example}{Example}{Examples}
\Crefname{example}{Example}{Examples}
\crefname{remark}{Remark}{Remarks}
\Crefname{remark}{Remark}{Remarks}
\crefname{equation}{equation}{equations}
\Crefname{equation}{Equation}{Equations}

\title{The  Collatz--Wielandt spectral theory for order-preserving homogeneous systems with nonlocal dispersal}
\author{ 
Lei Zhang\\[1mm]
School of Mathematics and Statistics, \\[1mm]Shaanxi Normal University, Xi’an, Shaanxi 710119, China
\and	
Xiao-Qiang Zhao\\[1mm]
Department of Mathematics and Statistics, \\[1mm]Memorial University of Newfoundland, St. John’s, NL, A1C 5S7, Canada
}
\date{}

\begin{document}
\maketitle

\begin{abstract}
	In this paper, we develop a  Collatz--Wielandt spectral theory for a class of nonlinear, order-preserving, and  homogeneous systems with nonlocal dispersal. 
	Under local positivity assumptions on the dispersal kernels and an irreducible lower-bound condition on a shifted reaction map, we prove that the lower and upper Collatz--Wielandt quantities coincide and obtain a  sup--inf/inf--sup characterization of their common value.  We further approximate this value from both sides by principal eigenvalues of suitable comparison operators and characterize when it is itself a principal eigenvalue. The irreducible lower-bound condition above guarantees uniqueness of the pointwise resolvent equation, yet all of the above results persist even when it is weakened to a spectral condition on the compact operators induced not by a possibly non-unique solution but by the maximal solution of that equation. We then apply these results to establish  
	threshold dynamics for order-preserving subhomogeneous systems, and also give a sufficient extinction criterion in the critical case.
\end{abstract}

\medskip
\noindent\textbf{Keywords.} Homogeneous maps; nonlocal dispersal; Collatz--Wielandt quantities; subhomogeneous systems; threshold dynamics.

\medskip
\noindent\textbf{2020 MSC. }  47J10, 47H07, 35R09, 37C65.

\section{Introduction}\label{sec:paper-introduction}

Nonlocal dispersal equations provide a natural framework for describing spatial movement when individuals can relocate over non-negligible distances. Unlike classical reaction--diffusion equations, the solution operators associated with nonlocal dispersal need not be compact, and this lack of compactness can create substantial difficulties in spectral analysis and in the study of long-term dynamics. Principal eigenvalues and related spectral quantities nevertheless remain fundamental tools for these problems. In particular, when a principal eigenfunction exists, the corresponding eigenvalue often serves as a threshold parameter for persistence and extinction. This has motivated extensive research on principal spectral theory for scalar equations and cooperative systems with nonlocal dispersal; see, for example, \cite{BateZhao2007JMAA,Coville2010JDE,ShenZhang2010JDE,BCV2016JFA,LiCovilleWang2017DCDS,BaoShen2017PAMS} and the references therein.

For linear cooperative systems with nonlocal dispersal, several complementary approaches have been developed to address the possible failure of compactness. Generalized Krein--Rutman theorems
\cite{EdmundsPotterStuart1972PRSA,Nussbaum1981FPT}
provide one approach, with applications to scalar equations and
cooperative systems with nonlocal dispersal
\cite{BateZhao2007JMAA,Coville2010JDE,LiangZhangZhao2019JDE,Zhang2024ADS}.
Perturbation theory for positive semigroups, developed by
B{\"u}rger \cite{Burger1988MZ}, has been used to establish
criteria for the existence of principal eigenvalues
\cite{ShenZhang2010JDE,ShenXie2015DCDS,BaoShen2017PAMS}.
The theory of resolvent-positive operators and their perturbations
\cite{Thieme1998DCDS} has also yielded principal eigenvalue existence
criteria for time-periodic cooperative systems and age-structured
models with nonlocal dispersal
\cite{LiangZhangZhao2019JDE,FengLiRuanXin2024SJMA,KangRuan2022MA}. When a principal eigenfunction does not exist, generalized principal eigenvalues and Collatz--Wielandt type formulas can still provide spectral information through positive test functions rather than through an eigenpair \cite{BCV2016JFA,LiCovilleWang2017DCDS,SuLiLouWang2023JMPA,SuWangZhang2023JDE,WangZhang2026JMPA}. 

The purpose of this paper is to study the Collatz--Wielandt characterization and principal eigenvalues of nonlinear homogeneous nonlocal operators of the form:
\begin{equation}
	(\mathcal Au)_i(x)=d_i\int_{\Omega}J_i(x,y)u_i(y)\,dy-d_i\chi_i(x)u_i(x)
	+[F_0(x,u(x))]_i,\qquad i=1,\ldots,m,
	\label{eq:operator}
\end{equation}
where $\Omega\subset\R^N$ is a bounded connected domain with smooth boundary, $d_i>0$ are the dispersal rates, the kernels $J_i$ and loss coefficients $\chi_i$ are continuous and nonnegative,
and $F_0(x,\cdot)$ is positively homogeneous of degree one. We assume that, after addition of a sufficiently large multiple of the identity, $F_0(x,\cdot)$ maps the positive cone into itself and is order preserving for every $x\in\overline\Omega$. Thus, the associated spectral problem may be nonlinear while retaining the order and homogeneity structures that underlie Perron--Frobenius and Collatz--Wielandt spectral theories.

Nonlinear homogeneous terms of this type arise naturally in structured population models. A representative example is the pair-formation function:
\[
h(a,b)=
\begin{cases}
	\displaystyle\frac{ab}{a+b},& a+b>0,\\[1ex]
	0,& a=b=0,
\end{cases}
\]
which is homogeneous but not additive. Such functions occur in two-sex population models \cite{Hadeler1988JMB,JinThieme2016DCDSB,Thieme2017JMB} and, more recently, in spatial models with pair formation \cite{WangZhangZhao2026CJM}. In these applications, the nonlinear reaction term may fail to be differentiable at the extinction state, so the usual linearization does not describe the leading-order low-density dynamics. If $F$ denotes the reaction term of the full nonlinear system, it is therefore natural to work instead with a homogeneous tangent $F_0$ satisfying
\begin{equation}
	\frac{F(x,\rho z)}{\rho}\longrightarrow F_0(x,z)
	\qquad\text{as }\rho\downarrow0.
	\label{eq:tangent}
\end{equation}
When $F$ is differentiable at zero, this reduces to $F_0(x,z)=D_zF(x,0)z$.  In general, however, $F_0$ may remain nonlinear. The spectral theory developed here is intended precisely for this setting.

Our framework is closely connected with nonlinear Perron--Frobenius theory for homogeneous order-preserving maps. Foundational results in ordered Banach spaces were established by Amann and Nussbaum \cite{Amann1976SIAMR,Nussbaum1981FPT,Nussbaum1988MAMS}, while nonlinear Krein--Rutman theorems and Collatz--Wielandt type characterizations were developed in \cite{Chang2009JSSC,Chang2014JFPTA}.  Further extensions to noncompact maps and continuity properties of cone spectral radii can be found in \cite{LemmensNussbaum2012,LemmensNussbaum2013PAMS,MN2010JFPTA}. Thieme \cite{Thieme2016CW,Thieme2017DCDSB,Thieme2017JMB,Thieme2024} systematically studied spectral radii, Collatz--Wielandt quantities, positive eigenvectors, and their applications to structured population dynamics. These theories provide an important abstract foundation for the present work, but their application to spatially heterogeneous nonlocal dispersal operators requires additional arguments that account simultaneously for the pointwise nonlinear reaction and the integral dispersal structure.

Two technical issues are central to our analysis. First, the pointwise resolvent associated with a nonlinear homogeneous reaction need not have the regularity enjoyed by a linear resolvent. In particular, for data on the boundary of the positive cone, uniqueness and continuous dependence on the spatial and spectral parameters may fail. Under an irreducible lower-bound condition on a shifted reaction map, we prove existence, uniqueness, and joint continuity of the pointwise resolvent on the whole cone. Without this condition, we construct a maximal resolvent by approximation from the interior of the cone. The resulting spatial profile may be only Borel measurable, but  after composition with the nonlocal dispersal operator, it yields compact continuous auxiliary maps. Second, nonnegative pointwise eigenvectors need not admit a continuous selection with respect to the spatial variable. We restrict the pointwise maps to a fixed invariant coordinate face and derive uniform resolvent estimates there.

Our first main objective is to establish a Collatz--Wielandt characterization for the nonlinear operator $\mathcal A$. Under local positivity assumptions on the dispersal kernels and the irreducible lower-bound condition on the shifted reaction, we prove that the lower and upper Collatz--Wielandt quantities coincide and obtain
\[
\lambda_{\rm CW}(\mathcal  A)
=\sup_{\phi\gg0}\ \min_{\substack{x\in\overline\Omega\\1\le i\le m}}
\frac{(\mathcal A\phi)_i(x)}{\phi_i(x)}
=\inf_{\phi\gg0}\ \max_{\substack{x\in\overline\Omega\\1\le i\le m}}
\frac{(\mathcal A\phi)_i(x)}{\phi_i(x)}.
\]
Moreover, the common value can be approximated from below and above by principal eigenvalues of suitable ordered comparison operators. We also characterize when $\lambda_{\mathrm{CW}}(\mathcal A)$ is itself a principal eigenvalue. Let $\lambda_{\mathrm{pt}}$ denote the maximum pointwise spectral threshold defined in Section~3 for the local homogeneous maps
\[
z\longmapsto F_0(x,z)-\operatorname{diag}\bigl(d_1\chi_1(x),\ldots,d_m\chi_m(x)\bigr)z.
\]
Then $\mathcal A$ has a principal eigenvalue if and only if
\[
    \lambda_{\mathrm{CW}}(\mathcal A)>\lambda_{\mathrm{pt}}.
\]
Accordingly,  the principal spectral theory for linear cooperative nonlocal systems is extended to a nonlinear homogeneous setting in which a classical linearization at the zero state may not be available.

Our second main objective is to connect the spectral theory with the global dynamics of order-preserving subhomogeneous systems. Classical results on stability and convergence for strongly monotone semiflows and order-preserving discrete-time systems can be found in \cite{Hirsch1988JRAM,DancerHess1991JRAM,Smith1995}. Motivated by recent work on nonlocal dispersal dynamics \cite{LinYeZhao2026JDE,WangZhang2026JMPA}, we develop an abstract threshold framework that does not require compactness of the underlying dynamical map. We take pointwise limits of the upper and lower iterates in the space of bounded Borel functions. Strong comparison shows that these limits coincide, so their common value is continuous. Differentiability at zero is not required,  while  irreducibility and strict subhomogeneity are each imposed at only one spatial point, with irreducibility restricted to strictly positive states. For the nonlinear nonlocal dispersal systems considered here, a strongly positive equilibrium exists if and only if the lower Collatz--Wielandt quantity is positive. When it exists, this equilibrium is unique among strongly positive equilibria and attracts every solution whose initial datum is nontrivial in each component. By contrast, negativity of the upper Collatz--Wielandt quantity implies exponential extinction. When the two Collatz--Wielandt quantities coincide, these alternatives are therefore determined by the sign of $\lambda_{\mathrm{CW}}(\mathcal A)$ away from the critical value. In the critical case $\lambda_{\mathrm{CW}}(\mathcal A)=0$, we prove extinction whenever there exists $\phi\in Y_{++}$ such that $\mathcal A\phi\le0$. We also provide an example showing that equality of the two Collatz--Wielandt quantities alone does not determine the critical dynamics.

The remainder of the paper is organized as follows. In Section~2, we collect the basic results on homogeneous order-preserving maps, cone spectral radii, and nonlinear resolvents that will be used later. In Section~3, we establish the Collatz--Wielandt characterization for homogeneous cooperative systems with nonlocal dispersal and develop the corresponding principal eigenvalue theory. In Section~4, we apply these spectral results to the threshold dynamics of order-preserving subhomogeneous systems with nonlocal dispersal, including the critical case. 
In the appendix, we  develop part metric criteria for the global attractivity of strongly positive fixed points 
without monotonicity or subhomogeneity, together with its existence based on one precompact orbit.

\section{Preliminaries}\label{sec:homogeneous-spectral-preliminaries}

Let \(E\ne\{0\}\) be a real Banach space with norm \(\left\lVert \cdot\right\rVert\),
ordered by a closed convex cone \(E_+\).  Throughout this section,
\(E_+\) is assumed to be normal and solid, and we write
\(E_{++}:=\operatorname{int}(E_+)\).  For \(u,v\in E\), we write \(u\le v\) if
\(v-u\in E_+\), \(u<v\) if \(u\le v\) and \(u\ne v\), and
\(u\ll v\) if \(v-u\in E_{++}\).  Every \(e\in E_{++}\) is an
\emph{order unit}: for each \(x\in E\), there exists \(c>0\) such that
\(-ce\le x\le ce\).  In particular, any two elements of \(E_{++}\)
dominate each other up to positive scalar multiples
(see, e.g., \cite[Definition~2.59 and Proposition~2.73]{Thieme2024}).

A map \(T:E_+\to E_+\) is \emph{order preserving} (or \emph{monotone}) if \(Tu\le Tv\)
whenever \(u\le v\), and \emph{positively homogeneous} if
\(T(cu)=cTu\) for all \(c\ge0\) and \(u\in E_+\).  For a positively
homogeneous map \(H:E_+\to E\), set
\[
    \left\lVert H\right\rVert_+
    :=\sup_{\substack{u\in E_+\\ \left\lVert u\right\rVert\le1}}\left\lVert Hu\right\rVert.
\]
Such a map is bounded in this norm whenever it is continuous at zero.
For a continuous, order-preserving, positively homogeneous map
\(T:E_+\to E_+\), its Bonsall spectral radius is
\[
    r_{\mathrm B}(T)
    :=\lim_{k\to\infty}\left\lVert T^k\right\rVert_+^{1/k}
    =\inf_{k\ge1}\left\lVert T^k\right\rVert_+^{1/k}
\]
(see, e.g., \cite[(5.1)]{Thieme2024}).  Its lower and upper
Collatz--Wielandt quantities with interior test elements are
\[
\begin{aligned}
    \operatorname{cw}_-^{\mathrm{int}}(T)
    &:=\sup_{u\in E_{++}}
      \sup\left\{\alpha\ge0:Tu\ge\alpha u\right\},\\
    \operatorname{cw}_+^{\mathrm{int}}(T)
    &:=\inf_{u\in E_{++}}
      \inf\left\{\beta\ge0:Tu\le\beta u\right\}.
\end{aligned}
\]
We also use the lower quantity with nonzero test elements in the closed
cone,
\[
    \operatorname{cw}_-^{\mathrm{cone}}(T)
    :=\sup_{0\ne u\in E_+}
      \sup\left\{\alpha\ge0:Tu\ge\alpha u\right\}
\]
(see, e.g., \cite[(5.23) and (6.1)]{Thieme2024}).  The following lemma
collects the spectral bounds and continuity properties used below.

\begin{lemma}\label{lem:homogeneous-spectral-bounds}
Let \(T:E_+\to E_+\) be continuous, positively homogeneous, and order
preserving.  Then the following statements are valid:
\begin{enumerate}[label=\textup{(\roman*)}]
    \item If \(Tu\ge\alpha u\) for some \(\alpha>0\) and
    \(u\in E_+\setminus\{0\}\), then \(r_{\mathrm B}(T)\ge\alpha\).

    \item If \(Tu\le\beta u\) for some \(\beta>0\) and
    \(u\in E_{++}\), then \(r_{\mathrm B}(T)\le\beta\).
    Consequently,
    \begin{equation}\label{eq:homogeneous-cw-bounds}
        \operatorname{cw}_-^{\mathrm{int}}(T)
        \le\operatorname{cw}_-^{\mathrm{cone}}(T)
        \le r_{\mathrm B}(T)
        \le\operatorname{cw}_+^{\mathrm{int}}(T).
    \end{equation}

    \item If \(T\phi=r\phi\) for some \(\phi\in E_{++}\), then
    \(r\ge0\) and
    \[
        \operatorname{cw}_-^{\mathrm{int}}(T)
        =\operatorname{cw}_-^{\mathrm{cone}}(T)
        =r_{\mathrm B}(T)
        =\operatorname{cw}_+^{\mathrm{int}}(T)=r.
    \]

    \item 
Let \(\{T_n\}\) be a sequence of continuous, positively
    homogeneous, and order-preserving maps from \(E_+\) to \(E_+\).
    If \(T\) has an eigenvector in \(E_{++}\) and
    \(\left\lVert T_n-T\right\rVert_+\to0\), then
    \(r_{\mathrm B}(T_n)\to r_{\mathrm B}(T)\).  Suppose further that
    \(T\) is compact, \(T\ne0\), and, for each \(n\),
    \(T_n\phi_n=r_{\mathrm B}(T_n)\phi_n\), where
    \(\phi_n\in E_{++}\) and \(\left\lVert \phi_n\right\rVert=1\).  If the normalized
    eigenvector \(\phi\in E_{++}\) of \(T\) at \(r_{\mathrm B}(T)\)
    is the only normalized eigenvector in \(E_+\setminus\{0\}\) at
    this eigenvalue, then \(\phi_n\to\phi\).
\end{enumerate}
\end{lemma}
\begin{proof}
The pointwise bounds in \textup{(i)}--\textup{(iii)} are the special
cases \(C=D=E_+\) of
\cite[Lemma~2.1, Corollary~2.7, and Corollary~2.6]{WZZ2023SIAP}.
The assertions for the Collatz--Wielandt characterizations follow directly
from their definitions and these bounds; see also
\cite[(5.30), (6.6), and Theorems~6.14--6.16]{Thieme2024}.
The spectral-radius assertion in \textup{(iv)} is the same special
case of \cite[Lemma~2.4]{WZZ2023SIAP}; see also
\cite[Corollary~4.4]{LemmensNussbaum2013PAMS}.
It remains to prove the eigenvector assertion in \textup{(iv)}.
Set \(r_n:=r_{\mathrm B}(T_n)\) and \(r:=r_{\mathrm B}(T)\).

Since \(T\ne0\) and \(T\phi=r\phi\) with \(\phi\in E_{++}\),
we have \(r>0\): otherwise the order-unit property and order
preservation would imply \(T=0\).  Hence \(r_n\to r>0\).
The sequence \(\{T_n\phi_n\}\) is relatively compact, because
\(T\) is compact and \(\left\lVert (T_n-T)\phi_n\right\rVert\to0\).
Since \(r_n\phi_n=T_n\phi_n\), the sequence \(\{\phi_n\}\) is
also relatively compact.  Every convergent subsequence has a limit
\(\phi_*\in E_+\) satisfying \(\left\lVert \phi_*\right\rVert=1\) and
\(T\phi_*=r\phi_*\).  By uniqueness, \(\phi_*=\phi\), and
therefore \(\phi_n\to\phi\).
\end{proof}

For a subadditive map \(T\), meaning that \(T(u+v)\le Tu+Tv\) for
all \(u,v\in E_+\), one also has
\(r_{\mathrm B}(T)=\operatorname{cw}_+^{\mathrm{int}}(T)\)
(see \cite[Theorems~6.14--6.16]{Thieme2024}).
In finite dimensions, the latter equality holds without subadditivity.
More precisely, if \(T:\mathbb{R}_+^m\to\mathbb{R}_+^m\) is continuous, order
preserving, and positively homogeneous, then
\begin{equation}\label{eq:finite-dimensional-cw-formula}
    \operatorname{cw}_-^{\mathrm{cone}}(T)
    =r_{\mathrm B}(T)
    =\operatorname{cw}_+^{\mathrm{int}}(T),
\end{equation}
and \(T\) has an eigenvector in \(\mathbb{R}_+^m\setminus\{0\}\) at
\(r_{\mathrm B}(T)\).  This eigenvector need not belong to
\(\mathbb{R}_{++}^m\)
(see \cite[Theorems~5.3.1 and~5.6.1, Corollary~5.4.2]{LemmensNussbaum2012}).

We next transfer these quantities to homogeneous maps that become
positive and order preserving after a scalar shift.  Let
\(A:E_+\to E\) be continuous and positively homogeneous, and assume
that, for some \(\omega>0\),
\[
    A^\omega:=A+\omega\operatorname{Id}_E:E_+\to E_+
\]
is order preserving.  Define
\[
\begin{aligned}
    \lambda_-^{\mathrm{int}}(A)
    &:=\sup_{u\in E_{++}}\sup\left\{\mu\in\mathbb{R}:Au\ge\mu u\right\},\\
    \lambda_+^{\mathrm{int}}(A)
    &:=\inf_{u\in E_{++}}\inf\left\{\mu\in\mathbb{R}:Au\le\mu u\right\},\\
    \lambda_-^{\mathrm{cone}}(A)
    &:=\sup_{0\ne u\in E_+}\sup\left\{\mu\in\mathbb{R}:Au\ge\mu u\right\}.
\end{aligned}
\]
Directly from the definitions,
\begin{equation}\label{eq:additive-cw-shift-relations}
    \operatorname{cw}_-^{\mathrm{int}}(A^\omega)
    =\omega+\lambda_-^{\mathrm{int}}(A),\quad
    \operatorname{cw}_-^{\mathrm{cone}}(A^\omega)
    =\omega+\lambda_-^{\mathrm{cone}}(A),\quad
    \operatorname{cw}_+^{\mathrm{int}}(A^\omega)
    =\omega+\lambda_+^{\mathrm{int}}(A).
\end{equation}
Thus \eqref{eq:homogeneous-cw-bounds} gives
\[
    \lambda_-^{\mathrm{int}}(A)
    \le\lambda_-^{\mathrm{cone}}(A)
    \le r_{\mathrm B}(A^\omega)-\omega
    \le\lambda_+^{\mathrm{int}}(A).
\]
When the three additive Collatz--Wielandt quantities coincide, we
denote their common value by \(\lambda_{\mathrm{CW}}(A)\).  In that
case, \(\lambda_{\mathrm{CW}}(A)=r_{\mathrm B}(A^\omega)-\omega\).

\begin{definition}\label{def:principal-eigenvalue}
A real number \(\lambda\) is called a \emph{principal eigenvalue} of \(A\)
if \(A\phi=\lambda\phi\) for some \(\phi\in E_{++}\).
\end{definition}

The eigenvalue equation is equivalent to
\(A^\omega\phi=(\lambda+\omega)\phi\).  By
\cref{lem:homogeneous-spectral-bounds}\textup{(iii)}, a principal
eigenvalue is unique whenever it exists.  We denote it by
\(\lambda_p(A)\); in this case,
\[
    \lambda_p(A)
    =\lambda_-^{\mathrm{int}}(A)
    =\lambda_-^{\mathrm{cone}}(A)
    =\lambda_+^{\mathrm{int}}(A)
    =r_{\mathrm B}(A^\omega)-\omega.
\]
If \(E=\mathbb{R}^m\) with \(E_+=\mathbb{R}_+^m\),
\eqref{eq:finite-dimensional-cw-formula} also yields
\begin{equation}\label{eq:finite-dimensional-additive-cw-formula}
    \lambda_-^{\mathrm{cone}}(A)
    =\lambda_+^{\mathrm{int}}(A)
    =r_{\mathrm B}(A^\omega)-\omega,
\end{equation}
whether or not a principal eigenvalue exists.  Since the left-hand
side is defined in terms of \(A\) alone, this value is independent
of the positive order-preserving shift.

\begin{example}\label{ex:interior-cw-lower-gap}
Let \(A=\operatorname{diag}(a_1,a_2)\) on \(\mathbb{R}_+^2\), where
\(a_1>a_2\).  Then
\[
    \lambda_-^{\mathrm{int}}(A)=a_2,
    \qquad
    \lambda_-^{\mathrm{cone}}(A)
    =\lambda_+^{\mathrm{int}}(A)=a_1.
\]
In particular, for the positive map
\(T=\operatorname{diag}(2,1/2)\), one has
\(r_{\mathrm B}(T)=2\) and
\(\operatorname{cw}_-^{\mathrm{int}}(T)=1/2\).
Thus, \(r_{\mathrm B}(T)>1\) does not in general imply
\(\operatorname{cw}_-^{\mathrm{int}}(T)>1\).
\end{example}

We now turn to resolvent equations.  The finite-dimensional Collatz--Wielandt characterization
\eqref{eq:finite-dimensional-cw-formula} provides the upper test
vector needed to solve such an equation when its right-hand side
belongs to the cone interior.

\begin{lemma}\label{lem:finite-dimensional-cw-resolvent}
Let \(T:\mathbb{R}_+^m\to\mathbb{R}_+^m\) be continuous, order preserving, and
positively homogeneous.  If \(\mu>r_{\mathrm B}(T)\) and
\(h\in\mathbb{R}_{++}^m\), then the equation
\[
    \mu v-T(v)=h
\]
has a unique solution \(v\in\mathbb{R}_{++}^m\).  This solution dominates
every nonnegative subsolution:
\begin{equation}\label{eq:finite-dimensional-resolvent-domination}
    \mu u-T(u)\le h
    \quad\Longrightarrow\quad u\le v,
    \qquad u\in\mathbb{R}_+^m.
\end{equation}
The resulting solution map \(h\mapsto v\) is order preserving on
\(\mathbb{R}_{++}^m\) and positively homogeneous for positive scalar multiples.
\end{lemma}
\begin{proof}
Choose \(\beta\in(r_{\mathrm B}(T),\mu)\).
By \eqref{eq:finite-dimensional-cw-formula}, there exists
\(q\in\mathbb{R}_{++}^m\) such that \(Tq\le\beta q\).
Fix \(L>0\) with \(h\le L(\mu-\beta)q\), and define
\[
    v_0=0,\qquad v_{n+1}=\mu^{-1}(T(v_n)+h).
\]
Since \(T(Lq)+h\le\mu Lq\), an induction shows that
\(0\le v_n\le v_{n+1}\le Lq\).  Thus \(v_n\to v\), and continuity
of \(T\) yields \(\mu v-T(v)=h\).  Since \(\mu v\ge h\gg0\),
we have \(v\gg0\).

To prove \eqref{eq:finite-dimensional-resolvent-domination}, suppose
that \(\mu u-T(u)\le h\) but \(u\not\le v\), and set
\(t:=\max_{1\le i\le m}u_i/v_i>1\).  Choose
\(k\in\{1,\ldots,m\}\) such that \(u_k=tv_k\).
Since \(u\le tv\), order preservation and homogeneity give
\(T(u)\le tT(v)\), and hence
\[
    h_k\ge\mu u_k-[T(u)]_k
    \ge t\{\mu v_k-[T(v)]_k\}
    =th_k>h_k,
\]
a contradiction.  If \(w\) is another solution for the same \(h\),
then \(w\gg0\), and the same comparison in both directions
gives \(w\le v\) and \(v\le w\).  Thus \(w=v\).
If \(h^{(1)}\le h^{(2)}\) and \(v^{(j)}\) is the solution for
\(h^{(j)}\), then \(\mu v^{(1)}-T(v^{(1)})\le h^{(2)}\), and the
domination property implies \(v^{(1)}\le v^{(2)}\).
Positive homogeneity follows from that of \(T\) and uniqueness.
\end{proof}

For a continuous, order-preserving, positively homogeneous map
\(S:E_+\to E_+\) and \(\mu>r_{\mathrm B}(S)\), the orbit series
\[
Q_\mu z:=\sum_{k=0}^{\infty}\mu^{-k-1}S^kz
\]
converges and satisfies the left-resolvent identity
\[
\mu Q_\mu z-Q_\mu(Sz)=z,\qquad z\in E_+.
\]
When \(S\) is additive, \(Q_\mu\) is the usual Neumann resolvent and
also satisfies \(\mu Q_\mu z-S(Q_\mu z)=z\).
For nonlinear \(S\), the latter identity need not hold
(see, e.g., \cite[Chapter~8]{Thieme2024}).

The next lemma present a method to find the principal eigenvalue.

\begin{lemma}\label{lem:resolvent-principal-eigenvalue-construction}
    Let \(S,C:E_+\to E_+\) be continuous, positively homogeneous, and
    order preserving, and set \(s:=r_{\mathrm B}(S)\).
    Assume that for every \(\mu>s\) and \(z\in E_+\), the equation
    \(\mu u-Su=z\) has a unique solution \(u=R_\mu z\in E_+\),
    that each \(R_\mu:E_+\to E_+\) is continuous, order preserving,
    and maps \(E_{++}\) into \(E_{++}\), and that 
    \(K_\mu:=C\circ R_\mu\) satisfies one of the following two
    conditions:
    \begin{enumerate}[label=\textup{(\roman*)}]
        \item The function \(\mu\mapsto r_{\mathrm B}(K_\mu)\) is
        continuous on \((s,\infty)\), tends to \(0\) as \(\mu\to\infty\),
        and satisfies \(r_{\mathrm B}(K_{\mu_0})>1\) for some \(\mu_0>s\).
        Moreover, whenever \(r_{\mathrm B}(K_\mu)=1\), there exists
        \(z\in E_{++}\) such that \(K_\mu z=z\).
        
        \item \(\mu_*:=r_{\mathrm B}(S+C)>s\), and there exists
        \(z\in E_{++}\) such that
        \(K_{\mu_*}z=r_{\mathrm B}(K_{\mu_*})z\).
    \end{enumerate}
    Then \(S+C\) has a principal eigenvalue greater than \(s\).
\end{lemma}

\begin{proof}
    Uniqueness and positive homogeneity of \(S\) imply that \(R_\mu\)
    is positively homogeneous, and continuity at zero gives boundedness.
    Hence \(K_\mu=C\circ R_\mu\) is bounded, continuous, positively
    homogeneous, and order preserving.
    
    For \textup{(i)}, continuity and the limit at infinity yield
    \(\mu_*>\mu_0\) such that \(r_{\mathrm B}(K_{\mu_*})=1\).
    Choose \(z\in E_{++}\) with \(K_{\mu_*}z=z\), and set
    \(u:=R_{\mu_*}z\in E_{++}\). Then
    \(\mu_*u-Su=z=Cu\), so \((S+C)u=\mu_*u\).
    By \cref{lem:homogeneous-spectral-bounds}\textup{(iii)},
    \(\mu_*=r_{\mathrm B}(S+C)>s\).
    
    For \textup{(ii)}, write \(\rho:=r_{\mathrm B}(K_{\mu_*})\),
    choose \(z\in E_{++}\) with \(K_{\mu_*}z=\rho z\), and set
    \(u:=R_{\mu_*}z\in E_{++}\).
    Since \(Cu=\rho z\) and \(\mu_*u-Su=z\), it follows that
    \[
    (S+C)u=\mu_*u+(\rho-1)z.
    \]
    If \(\rho>1\), the order-unit property implies
    \((S+C)u\ge(\mu_*+\varepsilon)u\) for some \(\varepsilon>0\).
    If \(\rho<1\), it follows that
    \((S+C)u\le(\mu_*-\varepsilon)u\) for some
    \(0<\varepsilon<\mu_*\).
    Both conclusions contradict
    \(\mu_*=r_{\mathrm B}(S+C)\) by
    \cref{lem:homogeneous-spectral-bounds}\textup{(i)--(ii)}.
    Thus \(\rho=1\), and \((S+C)u=\mu_*u\), proving the conclusion.
\end{proof}

\section{Collatz--Wielandt characterizations}
\label{sec:nonlocal-homogeneous-spectral-theory}

In this section, we establish the Collatz--Wielandt characterization and principal eigenvalue
criterion for order-preserving homogeneous nonlocal dispersal systems. 

Let \(\Omega\subset\mathbb{R}^N\) be a bounded connected domain with smooth boundary,
\(\mathcal I_m:=\{1,\ldots,m\}\), and
\[
    Y:=C(\overline\Omega;\mathbb{R}^m),\qquad
    Y_+:=C(\overline\Omega;\mathbb{R}_+^m),\qquad
    Y_{++}:=\operatorname{int}(Y_+).
\]
Set \(\mathbf 1_m:=(1,\ldots,1)^\top\), and let \(\mathbf 1_Y\in Y\)
denote the constant function with value \(\mathbf 1_m\).
We use the pointwise order and the norm
$\left\lVert u\right\rVert_\infty
    :=\max_{\substack{x\in\overline\Omega, \, i\in\mathcal I_m}}|u_i(x)|$. 
We assume that 
\begin{itemize}[topsep=.5\baselineskip]
    \item[\textup{(A1)}] For \(i\in\mathcal I_m\),
    \(J_i\in C(\mathbb{R}^N\times\mathbb{R}^N)\) is nonnegative,
    \(J_i(x,x)>0\) for \(x\in\overline\Omega\), and
    $\int_{\mathbb{R}^N}J_i(y,x)\,\,\mathrm{d} y=1$ for all  $x\in\mathbb{R}^N$.
    \item[\textup{(A2)}] The map
    $F_0:\overline\Omega\times\mathbb{R}_+^m\longrightarrow\mathbb{R}^m$
    is continuous, and \(F_0(x,\cdot)\) is positively homogeneous for
    every \(x\in\overline\Omega\).  Moreover, there exists
    \(\gamma_0\ge0\) such that  $F_0(x,\cdot)+\gamma_0\operatorname{Id}_{\mathbb{R}^m}$ maps \(\mathbb{R}_+^m\) into itself and is order preserving for every
    \(x\in\overline\Omega\).
    \item[\textup{(A3)}] For every \(x\in\overline\Omega\), there is a
    nonnegative irreducible \(m\times m\) matrix \(P_x\) such that, for
    \(u,v\in\mathbb{R}_+^m\) with \(v\le u\),
    \[
        [F_0(x,u)+\gamma_0u]
        -[F_0(x,v)+\gamma_0v]
        \ge P_x(u-v).
    \]
\end{itemize}
For instance, if \(F_0(x,z)=M(x)z+H_0(x,z)\), with \(M\)
continuous and cooperative and \(H_0\) continuous, nonnegative,
order preserving, and positively homogeneous, then \textup{(A2)} holds
for \(\gamma_0\ge\max_{x,i}[-m_{ii}(x)]_+\), where
\([s]_+:=\max\{s,0\}\).  If each \(M(x)\) is irreducible,
\textup{(A3)} holds with \(P_x=M(x)+\gamma_0\operatorname{Id}_{\mathbb{R}^m}\).
Increasing \(\gamma_0\) preserves both assumptions with the same \(P_x\).

Fix \(\mathbf d=(d_1,\ldots,d_m)\in(0,\infty)^m\), and write
\(d_{\min}:=\min_{i\in\mathcal I_m}d_i\).
Here \(J_i(x,y)\) describes dispersal from \(y\) to \(x\).  For each
\(i\in\mathcal I_m\), choose
\[
    \chi_i(x):=
    \begin{cases}
        1, & \text{Dirichlet-type dispersal},\\[2pt]
        \displaystyle\int_\Omega J_i(y,x)\,\,\mathrm{d} y,
        & \text{Neumann-type dispersal},
    \end{cases}
    \qquad x\in\overline\Omega.
\]
Both choices give a nonnegative \(\chi_i\in C(\overline\Omega)\).
Define
\begin{equation}\label{eq:nonlocal-gain-operator}
    (\mathcal Ju)_i(x)
    :=d_i\int_\Omega J_i(x,y)u_i(y)\,\,\mathrm{d} y.
\end{equation}
The homogeneous nonlocal operator is
\begin{equation}\label{eq:homogeneous-nonlocal-operator}
    (\mathcal Au)_i(x)
    :=d_i\int_\Omega J_i(x,y)u_i(y)\,\,\mathrm{d} y
      -d_i\chi_i(x)u_i(x)+[F_0(x,u(x))]_i,
    \qquad u\in Y_+.
\end{equation}
It is positively homogeneous but need not map \(Y_+\) into itself because
of the loss term.  For \(\omega>0\), set
\[
    G^{\omega}(x,z)
    :=F_0(x,z)
      +\operatorname{diag}\bigl(
        \omega-d_1\chi_1(x),\ldots,
        \omega-d_m\chi_m(x)
      \bigr)z.
\]
For \(u\in Y_+\), set
\begin{equation}\label{eq:shifted-operator-decomposition}
    (\mathcal G^{\omega}u)(x)
    :=G^{\omega}(x,u(x)),
    \qquad
    \mathcal A^{\,\omega}
    :=\mathcal A+\omega\operatorname{Id}_Y
    =\mathcal J+\mathcal G^{\omega}.
\end{equation}

Choose \(\omega>0\) so large that, for every
\(x\in\overline\Omega\) and \(i\in\mathcal I_m\),
\begin{equation}\label{eq:admissible-positive-shift}
    \omega-\gamma_0-d_i\chi_i(x)>0.
\end{equation}
Assumption \textup{(A2)} and \eqref{eq:admissible-positive-shift} show that every
\(G^{\omega}(x,\cdot)\) maps \(\mathbb{R}_+^m\) into itself and is
order preserving.  If \textup{(A3)} also holds, its nonnegative diagonal
part and \textup{(A3)} imply
\begin{equation}\label{eq:shifted-reaction-irreducible-bound}
    G^{\omega}(x,u)-G^{\omega}(x,v)
    \ge P_x(u-v),
    \qquad 0\le v\le u.
\end{equation}

Fix this shift and write
\[
    G_x:=G^{\omega}(x,\cdot),\qquad
    \mathcal G:=\mathcal G^{\omega},\qquad
    g(x):=r_{\mathrm B}(G_x),\qquad
    \eta:=\max_{x\in\overline\Omega}g(x),\qquad
    \lambda_{\mathrm{pt}}:=\eta-\omega.
\]
The maximum is well defined by
\cref{lem:pointwise-spectral-data}\textup{(i)}.  Moreover,
\eqref{eq:admissible-positive-shift} gives \(G_xz\ge cz\) for some
\(c>0\), uniformly in \(x\), so \(g(x)\ge c\).
The map \(\mathcal A^{\,\omega}=\mathcal J+\mathcal G\) is positive,
continuous, order preserving, and positively homogeneous.
By \eqref{eq:finite-dimensional-additive-cw-formula},
\(r_{\mathrm B}(G^{\omega'}(x,\cdot))-\omega'=g(x)-\omega\)
for every admissible shift \(\omega'\); hence
\(\lambda_{\mathrm{pt}}\) is independent of the shift.

We first establish existence of pointwise solutions on the whole cone
and, under \textup{(A3)}, the properties of the resulting resolvent.
For the linear case, such a result  follows from inverse positivity (see \cite[Corollary~4.3.2\textup{(4)}]{Smith1995}).

\begin{lemma}\label{lem:irreducible-pointwise-resolvent}
 Let  \textup{(A2)} hold, and fix \(x\in\overline\Omega\) and \(\nu>g(x)\).
    For every \(h\in\mathbb{R}_+^m\), the equation
    \begin{equation}\label{eq:pointwise-resolvent-equation}
        \nu v-G_x(v)=h
    \end{equation}
    has a solution \(v\in\mathbb{R}_+^m\).
    If \textup{(A3)} also holds, the solution is unique, and the solution
    map \(\mathscr R_{x,\nu}:\mathbb{R}_+^m\to\mathbb{R}_+^m\) is positively homogeneous,
    order preserving, and satisfies
    \[
    0\le h^{(1)}<h^{(2)}
    \quad\Longrightarrow\quad
    \mathscr R_{x,\nu}h^{(1)}\ll\mathscr R_{x,\nu}h^{(2)}.
    \]
Under \textup{(A3)}, the map
    \((x,\nu,h)\mapsto\mathscr R_{x,\nu}h\) is jointly continuous
    for \(\nu>g(x)\) and \(h\in\mathbb{R}_+^m\).

\end{lemma}

\begin{proof}
For convenience, write \(G:=G_x\).  We proceed with four steps.

\emph{Step 1.}  (Existence by monotone iteration)\, 
The iteration \(v_0=0\), \(v_{n+1}=\nu^{-1}(G(v_n)+h)\)
from the proof of \cref{lem:finite-dimensional-cw-resolvent} remains
nondecreasing and bounded for \(h\in\mathbb{R}_+^m\).  Its limit solves
\eqref{eq:pointwise-resolvent-equation}.

\smallskip
\emph{Step 2.}  (Strict positivity and uniqueness)\, 
Assume that \textup{(A3)} holds, and write \(P=P_x\).  Then
\eqref{eq:shifted-reaction-irreducible-bound} reads
\(G(u)-G(v)\ge P(u-v)\) for \(0\le v\le u\).
We first note that
\[
    0\ne y\in\mathbb{R}_+^m,\quad \nu y\ge Py
    \quad\Longrightarrow\quad y\gg0.
\]
Indeed, otherwise
\(I:=\{i:y_i=0\}\) is a nonempty proper subset of \(\mathcal I_m\).
For every \(i\in I\),
\[
    0=\nu y_i\ge(Py)_i
      =\sum_{j\notin I}p_{ij}y_j\ge0.
\]
Since \(y_j>0\) for \(j\notin I\), this would imply
\(p_{ij}=0\) for every \(i\in I\) and \(j\notin I\), contrary to the
irreducibility of \(P\).

If \(h=0\), then \(v=0\) is a solution.  A
nonzero solution would satisfy \(G(v)=\nu v\), and
\cref{lem:homogeneous-spectral-bounds}\textup{(i)} would imply \(r_{\mathrm B}(G)\ge\nu\), contrary to
\(\nu>g(x)\).

Now let \(h\ne0\).  Every solution is strictly positive.  Indeed,
positive homogeneity implies \(G(0)=0\), so a solution cannot be zero.
Moreover,
\eqref{eq:shifted-reaction-irreducible-bound} implies
\[
    \nu v=G(v)+h\ge Pv+h\ge Pv.
\]
The preceding implication shows that \(v\gg0\).

Let \(u\) and \(v\) be two solutions for the same nonzero \(h\).
If \(u\ne v\), then, after interchanging them if necessary,
\[
\alpha:=\max_{i\in\mathcal I_m}\frac{[u]_i}{[v]_i}>1.
\]
Choose \(k\in\mathcal I_m\) at which the maximum is attained, and set
\(w:=\alpha v-u\).  Then \(w\ge0\) and \([w]_k=0\).  Moreover, \(w\ne0\);
otherwise \(u=\alpha v\), and positive homogeneity of \(G\) would give
\(h=\nu u-G(u)=\alpha[\nu v-G(v)]=\alpha h\), contrary to
\(h\ne0\) and \(\alpha>1\).

Using the two resolvent equations, positive homogeneity, and
\eqref{eq:shifted-reaction-irreducible-bound}, we obtain
\[
\nu w
=G(\alpha v)-G(u)+(\alpha-1)h
\ge Pw+(\alpha-1)h
\ge Pw.
\]
Since \(0\ne w\in\mathbb{R}_+^m\), the implication proved above yields
\(w\gg0\), contradicting \([w]_k=0\).  Therefore \(u=v\), and the
solution is unique.

\smallskip
\emph{Step 3. }  (Positive homogeneity and strong comparison)\, 
If \(v=\mathscr R_{x,\nu}h\) and \(t\ge0\), positive homogeneity of
\(G\) shows that \(\nu(tv)-G(tv)=th\).  Uniqueness therefore implies
\(\mathscr R_{x,\nu}(th)=t\mathscr R_{x,\nu}h\).

Let \(h^{(1)}\le h^{(2)}\).  For \(j=1,2\), apply the iteration in the
existence part with \(h=h^{(j)}\), and denote the resulting sequence by
\(\{v_n^{(j)}\}\).  Induction yields
\(v_n^{(1)}\le v_n^{(2)}\) for every \(n\).  Passing to the limits, we obtain
\(
    \mathscr R_{x,\nu}h^{(1)}\le\mathscr R_{x,\nu}h^{(2)}.
\)

If \(h^{(1)}<h^{(2)}\), set
\(u^{(j)}:=\mathscr R_{x,\nu}h^{(j)}\) for \(j=1,2\)
and \(z:=u^{(2)}-u^{(1)}\).
Then \(z\ge0\), and \(z\ne0\) because equality of the two solutions
would imply \(h^{(1)}=h^{(2)}\).  Moreover,
\[
    \nu z=G(u^{(2)})-G(u^{(1)})+(h^{(2)}-h^{(1)})
    \ge Pz+(h^{(2)}-h^{(1)})\ge Pz.
\]
The same implication shows that \(z\gg0\).

\smallskip
\emph{Step 4.} (Joint continuity)\,   Consider
\((x_n,\nu_n,h_n)\to(x,\nu,h)\), where \(\nu_n>g(x_n)\),
\(\nu>g(x)\), and \(h_n,h\in\mathbb{R}_+^m\), and set
\(v_n:=\mathscr R_{x_n,\nu_n}h_n\).  If \(\{v_n\}\) were unbounded,
then, after passing to a subsequence,
\(\left\lVert v_n\right\rVert_\infty\to\infty\) and
\(v_n/\left\lVert v_n\right\rVert_\infty\to w\ge0\), with
\(\left\lVert w\right\rVert_\infty=1\).  Dividing the resolvent equation
by \(\left\lVert v_n\right\rVert_\infty\) and passing to the limit, we find
\(G_x(w)=\nu w\), contradicting \(\nu>g(x)\) by
\cref{lem:homogeneous-spectral-bounds}\textup{(i)}.  Thus
\(\{v_n\}\) is bounded, and every limit point solves
\(\nu v-G_x(v)=h\).  Uniqueness implies that every such limit point is
\(\mathscr R_{x,\nu}h\), and hence \(v_n\to\mathscr R_{x,\nu}h\).
\end{proof}

\begin{lemma}\label{lem:pointwise-spectral-data}
Let  \textup{(A2)} hold.  Then the following statements are valid:
\begin{enumerate}[label=\textup{(\roman*)}]
    \item The function \(g\) is continuous, and
    \(
        r_{\mathrm B}(\mathcal G)
        =
        \max_{x\in\overline\Omega}
        g(x).
    \)

    \item If,  in addition,  \textup{(A3)} holds,  then for every
    \(x\in\overline\Omega\), the map
    \(G_x\) has a unique eigenvector
    \(\varphi(x)\in\mathbb{R}_+^m\setminus\{0\}\), up to a positive scalar
    multiple, at \(g(x)\), and this eigenvector
    belongs to \(\mathbb{R}_{++}^m\).  With the normalization
    \(\left\lVert \varphi(x)\right\rVert_\infty=1\), the map
    \(
        x\longmapsto\varphi(x)
    \)
    is continuous.
\end{enumerate}
\end{lemma}
\begin{proof}
\textup{(i)} On the finite-dimensional polyhedral cone \(\mathbb{R}_+^m\),
the cone and Bonsall spectral radii agree and depend continuously on
the map in the cone norm
(see \cite[Theorem~5.3.1]{LemmensNussbaum2012} and
\cite[Corollary~4.5]{LemmensNussbaum2013PAMS}).
Since \(x\mapsto G_x\) is continuous in this norm, \(g\) is continuous.

For every \(k\ge1\), order preservation gives
\[
    \left\lVert \mathcal G^k\right\rVert_+
    =\left\lVert \mathcal G^k\mathbf 1_Y\right\rVert_\infty
    =\max_{x\in\overline\Omega}\left\lVert G_x^k\mathbf 1_m\right\rVert_\infty
    =\max_{x\in\overline\Omega}\left\lVert G_x^k\right\rVert_+.
\]

The functions
\(x\mapsto\left\lVert G_x^{2^j}\right\rVert_+^{\,2^{-j}}\)
are continuous and decrease pointwise to \(g\) as \(j\to\infty\).
Since \(g\) is continuous, the convergence is uniform by Dini's theorem. Hence
\[
r_{\mathrm B}(\mathcal G)
=\lim_{j\to\infty}
\max_{x\in\overline\Omega}\left\lVert G_x^{2^j}\right\rVert_+^{\,2^{-j}}
=\max_{x\in\overline\Omega}g(x).
\]

(ii)
Set \(r_x:=r_{\mathrm B}(G_x)=g(x)\).  By \textup{(A2)},
\eqref{eq:admissible-positive-shift}, and
\cref{lem:homogeneous-spectral-bounds}\textup{(i)}, we have \(r_x>0\).
The finite-dimensional spectral result recalled in
\cref{sec:homogeneous-spectral-preliminaries} gives
\(0\ne\phi\in\mathbb{R}_+^m\) such that \(G_x\phi=r_x\phi\).
Fix \(\nu>r_x\).  The resolvent in
\cref{lem:irreducible-pointwise-resolvent} satisfies
\(\mathscr R_{x,\nu}0=0\) and
\(\mathscr R_{x,\nu}\phi=(\nu-r_x)^{-1}\phi\).
Since \(\phi>0\), we have
\(0=\mathscr R_{x,\nu}0\ll\mathscr R_{x,\nu}\phi\) by strong order preservation, and hence
\(\phi\gg0\).

\smallskip
Let \(0\ne\psi\in\mathbb R_+^m\) satisfy \(G_x\psi=r_x\psi\).
As above, \(\psi\gg0\).
Set \(t:=\max_{i\in\mathcal I_m}\phi_i/\psi_i>0\).
Then \(\phi\le t\psi\), with equality in at least one component.
If \(\phi\ne t\psi\), strong order preservation implies
\(\mathscr R_{x,\nu}\phi\ll\mathscr R_{x,\nu}(t\psi)\).
Since \(\mathscr R_{x,\nu}\phi=\phi/(\nu-r_x)\) and
\(\mathscr R_{x,\nu}(t\psi)=t\psi/(\nu-r_x)\), with \(\nu>r_x\),
this implies \(\phi\ll t\psi\), a contradiction.
Thus \(\phi=t\psi\), proving uniqueness up to a positive scalar multiple.

\smallskip
Let \(\{x_n\}\subset\overline\Omega\) satisfy \(x_n\to x\).  Joint
continuity of the pointwise maps and compactness
of the positive unit ball give
\(\left\lVert G_{x_n}-G_x\right\rVert_+\to0\).
These maps are compact
and their normalized nonzero cone eigenvectors are unique.  Therefore
\cref{lem:homogeneous-spectral-bounds}\textup{(iv)} yields
\(g(x_n)\to g(x)\) and
\(\varphi(x_n)\to\varphi(x)\).
Thus \(x\mapsto\varphi(x)\) is continuous.
\end{proof}

We now lift the pointwise resolvent to \(Y_+\) and compose it with
\(\mathcal J\).  By \cref{lem:pointwise-spectral-data}\textup{(i)},
\(r_{\mathrm B}(\mathcal G)=\eta\).  Assumption \textup{(A1)} and
compactness give constants \(c_J,r_J>0\) such that, for
\(x,y\in\overline\Omega\),
\begin{equation}\label{eq:uniform-local-kernel-positivity}
    J_i(x,y)\ge c_J
    \quad\text{whenever }|x-y|<r_J,\quad i\in\mathcal I_m.
\end{equation}

\begin{lemma}\label{lem:function-space-resolvent}
   Let  \textup{(A1)}--\textup{(A3)} hold.  For \(\mu>\eta\) and \(f\in Y_+\), set
    \begin{equation}\label{eq:function-space-resolvent-definition}
        (R_\mu f)(x):=\mathscr R_{x,\mu}(f(x)),
        \qquad K_\mu:=\mathcal J\circ R_\mu,
    \end{equation}
    where \(\mathscr R_{x,\mu}\) is defined in
    \cref{lem:irreducible-pointwise-resolvent}.  Then the following statements are valid:
    \begin{enumerate}[label=\textup{(\roman*)}]
        \item \(R_\mu:Y_+\to Y_+\) is bounded, continuous, positively
        homogeneous, and order preserving, with
        \(R_\mu(Y_{++})\subset Y_{++}\).
        For each \(f\in Y_+\), \(R_\mu f\) is the unique solution in \(Y_+\)
        of \(\mu u-\mathcal Gu=f\).
        
        \item \(K_\mu\) is compact, continuous, positively homogeneous,
        and order preserving.  The operator \(K_\mu\) is eventually strongly positive, that is, some positive power of \(K_\mu\) maps
        \(Y_+\setminus\{0\}\) into \(Y_{++}\), and \(K_\mu\) has an
        eigenvector in \(Y_{++}\) at \(r_{\mathrm B}(K_\mu)>0\).
        
        \item \(\mu\mapsto r_{\mathrm B}(K_\mu)\) is continuous on
        \((\eta,\infty)\) and tends to \(0\) as \(\mu\to\infty\).
    \end{enumerate}
\end{lemma}
\begin{proof}
\textup{(i)}
If \(f\in Y_+\), joint continuity in \cref{lem:irreducible-pointwise-resolvent} shows that
\(x\mapsto\mathscr R_{x,\mu}f(x)\) is continuous, and hence
\(R_{\mu} f\in Y_+\).  For every \(L>0\), the pointwise resolvent is
uniformly continuous and bounded on the compact set
\(\overline\Omega\times\{\mu\}\times
\{h\in\mathbb{R}_+^m:\left\lVert h\right\rVert_\infty\le L\}\), which lies in its domain because
\(\mu>\eta\ge g(x)\).  Thus, if \(\{f_n\}\subset Y_+\) and
\(f_n\to f\), then \(R_{\mu} f_n\to R_{\mu} f\) in the supremum norm.  Taking
\(L=1\) also shows that \(\left\lVert R_{\mu}\right\rVert_+<\infty\).
Equation \eqref{eq:pointwise-resolvent-equation} and uniqueness show
that it is the unique solution map for \(\mu u-\mathcal Gu=f\).
Positive homogeneity and order
preservation follow from \cref{lem:irreducible-pointwise-resolvent}.  If
\(f\in Y_{++}\), then
\((R_{\mu}f)(x)\gg0\) for every \(x\), by the same lemma; continuity and compactness of
\(\overline\Omega\) then imply \(R_{\mu}f\in Y_{++}\).  This proves
\textup{(i)}.

\smallskip

\textup{(ii)}
The operator \(\mathcal J\) is positive linear and compact by the
Arzelà--Ascoli theorem.  Together with \textup{(i)}, this shows that
\(K_{\mu}=\mathcal J\circ R_{\mu}\) is compact, continuous, positively
homogeneous, and order preserving.

We next prove eventual strong positivity.  Every nonempty relatively
open subset \(V\) of \(\overline\Omega\) satisfies
\(|V\cap\Omega|>0\), because \(\Omega\) is open and dense in
\(\overline\Omega\).  By compactness, choose a finite cover
\[
    U_j:=B(x_j,r_J/4)\cap\overline\Omega,
    \qquad j=1,\ldots,\ell.
\]
Join two distinct vertices \(j\) and \(k\) whenever
\(U_j\cap U_k\ne\emptyset\).  This graph is connected.  Otherwise, the
unions of the sets indexed by one graph component and by all remaining
components would separate \(\overline\Omega\).  If
\(z\in U_j\cap U_k\), the triangle inequality along
\(x,x_k,z,x_j,y\) gives \(|x-y|<r_J\) for every
\(x\in U_k\) and \(y\in U_j\).

Let \(0\ne f\in Y_+\), and choose \(x_*\in U_{j_*}\) with
\(f(x_*)\ne0\).  By \cref{lem:irreducible-pointwise-resolvent},
\((R_\mu f)(x_*)\gg0\).  Continuity and
\eqref{eq:uniform-local-kernel-positivity} therefore give
\(K_\mu f(x)\gg0\) for every \(x\in U_{j_*}\).
More generally, let \(h\in Y_+\) satisfy \(h(y)\ne0\) for every
\(y\in U_j\).  If \(U_j\cap U_k\ne\varnothing\), strong comparison and
\eqref{eq:uniform-local-kernel-positivity} give
\[
[K_\mu h]_i(x)
\ge d_i c_J\int_{U_j\cap\Omega}[R_\mu h]_i(y)\,\,\mathrm{d} y>0,
\qquad x\in U_k,\quad i\in\mathcal I_m.
\]
Thus one application of \(K_\mu\) propagates positivity from \(U_j\)
to every intersecting \(U_k\).
Every vertex is connected to \(j_*\) by a path of at most
\(\ell-1\) edges.  Starting from \(K_\mu f\), positivity therefore
reaches every covering set within \(\ell-1\) further iterations
and is preserved thereafter.  Hence
\(K_\mu^\ell f(x)\gg0\) throughout \(\overline\Omega\).
Continuity and compactness yield \(K_\mu^\ell f\in Y_{++}\),
with \(\ell\) depending only on the fixed cover.

Finally, \textup{(i)} and local kernel positivity give
\(K_\mu\mathbf 1_Y\in Y_{++}\), so
\(K_\mu\mathbf 1_Y\ge c\mathbf 1_Y\) for some \(c>0\).
Thus \(r:=r_{\mathrm B}(K_\mu)\ge c>0\) by
\cref{lem:homogeneous-spectral-bounds}\textup{(i)}.
The nonlinear Krein--Rutman theorem
\cite[Corollary~4.6]{MN2010JFPTA} yields
\(0\ne z\in Y_+\) with \(K_\mu z=rz\).
Since \(z=r^{-\ell}K_\mu^\ell z\in Y_{++}\),
the proof of \textup{(ii)} is complete.

\smallskip

\textup{(iii)}
Suppose that \(\{\mu_n\}\subset(\eta,\infty)\) and
\(\mu_n\to\mu>\eta\).  A compact interval
\(I\subset(\eta,\infty)\) contains \(\mu\) and all sufficiently
large \(\mu_n\).  The set
\[
    \overline\Omega\times I\times
    \left\{h\in\mathbb{R}_+^m:\left\lVert h\right\rVert_\infty\le1\right\}
\]
is a compact subset of the domain on which the pointwise resolvent is
jointly continuous.  Uniform continuity on this set implies
\[
    \left\lVert R_{\mu_n}-R_{\mu}\right\rVert_+\longrightarrow0,
    \qquad
    \left\lVert K_{\mu_n}-K_{\mu}\right\rVert_+
    \le\left\lVert \mathcal J\right\rVert_+
       \left\lVert R_{\mu_n}-R_{\mu}\right\rVert_+\longrightarrow0.
\]
Since \(K_{\mu}\) has an interior eigenvector by \textup{(ii)},
\cref{lem:homogeneous-spectral-bounds}\textup{(iv)} yields
\(
    r_{\mathrm B}(K_{\mu_n})\longrightarrow r_{\mathrm B}(K_{\mu}).
\)

For \(\mu>\left\lVert \mathcal G\right\rVert_+\), the resolvent equation
\(\mu R_\mu f=\mathcal G(R_\mu f)+f\) gives
\((\mu-\left\lVert \mathcal G\right\rVert_+)\left\lVert R_\mu f\right\rVert_\infty
\le\left\lVert f\right\rVert_\infty\).  Hence
\[
    r_{\mathrm B}(K_\mu)
    \le\left\lVert K_\mu\right\rVert_+
    \le\frac{\left\lVert \mathcal J\right\rVert_+}
         {\mu-\left\lVert \mathcal G\right\rVert_+}
    \longrightarrow0.
\]
This proves \textup{(iii)}.
\end{proof}

The following local criterion supplies the eigenfunctions used in the
ordered approximation of \(\mathcal A\).

\begin{lemma}\label{lem:flat-maximum-eigenfunction}
Let  \textup{(A1)}--\textup{(A3)} hold.  If \(g\equiv\eta\) on a nonempty
relatively open subset of \(\overline\Omega\), then
\(\mathcal A^{\,\omega}\) has an interior eigenvector at
\(r_{\mathrm B}(\mathcal A^{\,\omega})\).
\end{lemma}
\begin{proof}
We adapt the local resolvent test in
\cite[Theorem~2.1 and its proof]{LiCovilleWang2017DCDS},
\cite[Proposition~3.4 and Lemma~4.1\textup{(1)}]{BaoShen2017PAMS}, and
\cite[proof of Lemma~2.1 and Lemma~A.1\textup{(iii)}]{WangZhang2026JMPA}.

Since \(r_{\mathrm B}(\mathcal G)=\eta\),
\cref{lem:function-space-resolvent} and
\cref{lem:resolvent-principal-eigenvalue-construction}\textup{(i)} with
\(S=\mathcal G\) and \(C=\mathcal J\) reduce the proof to finding
\(\mu>\eta\) with \(r_{\mathrm B}(K_\mu)>1\).

Choose \(x_0\in\Omega\) and \(\delta>0\) such that
\(g\equiv\eta\) on
\(\overline{B(x_0,2\delta)}\subset\Omega\) and \(3\delta<r_J\).
Let \(p\in C(\overline\Omega;[0,1])\) equal \(1\) on
\(\overline{B(x_0,\delta)}\) and \(0\) outside
\(B(x_0,2\delta)\), and set \(h=p\varphi\), where \(\varphi\) is the
normalized eigenvector field from
\cref{lem:pointwise-spectral-data}\textup{(ii)}.
By positive homogeneity, \(\mathcal Gh=\eta h\), so uniqueness of
the resolvent yields \(R_\mu h=(\mu-\eta)^{-1}h\) for every \(\mu>\eta\).

Set \(c_1:=\min_{y\in\overline{B(x_0,\delta)},\,i\in\mathcal I_m}
\varphi_i(y)>0\) and
\(c:=d_{\min}c_Jc_1|B(x_0,\delta)|\).  Choose
\(\eta<\mu\le\eta+c/2\).
Since \(h\le\mathbf 1_Y\), \eqref{eq:uniform-local-kernel-positivity} gives, for
\(x\in B(x_0,2\delta)\) and \(i\in\mathcal I_m\),
\[
    [K_\mu h]_i(x)
    \ge\frac{c}{\mu-\eta}\ge2\ge2h_i(x).
\]
Outside \(B(x_0,2\delta)\), one has \(h=0\); hence
\(K_\mu h\ge2h\) on \(\overline\Omega\).  Therefore
\(r_{\mathrm B}(K_\mu)\ge2>1\) by
\cref{lem:homogeneous-spectral-bounds}\textup{(i)}, as required.
\end{proof}

We prove that the three Collatz--Wielandt quantities coincide and approximate their common value from both sides by principal eigenvalues of ordered comparison operators.

\begin{theorem}
	\label{thm:nonlocal-cw-characterization}
	Assume that \textup{(A1)}--\textup{(A3)} hold.  Then we have
	\begin{equation}\label{eq:nonlocal-cw-spectral-identity}
		\lambda_-^{\mathrm{int}}(\mathcal A)
		=\lambda_-^{\mathrm{cone}}(\mathcal A)
		=\lambda_+^{\mathrm{int}}(\mathcal A)
		=:\lambda_{\mathrm{CW}}(\mathcal A)
		=r_{\mathrm B}(\mathcal A^{\,\omega})-\omega.
	\end{equation}
Moreover, for every sufficiently small \(\varepsilon>0\), there exist
    continuous, positively homogeneous operators
    \(\mathcal A_\varepsilon^\pm:Y_+\to Y\) such that
    \[
        \mathcal A_\varepsilon^-\le\mathcal A\le\mathcal A_\varepsilon^+,
        \qquad
        \left\lVert\mathcal A_\varepsilon^\pm-\mathcal A\right\rVert_+
        \le2\varepsilon.
    \]
    These operators have principal eigenvalues
    \(\lambda_{p,\varepsilon}^-\) and
    \(\lambda_{p,\varepsilon}^+\), respectively, satisfying
    \(\lambda_{p,\varepsilon}^-\le\lambda_{\mathrm{CW}}(\mathcal A)
    \le\lambda_{p,\varepsilon}^+\) and
    \(\lambda_{p,\varepsilon}^+-\lambda_{p,\varepsilon}^-=3\varepsilon\).
    Consequently,
    \(\lambda_{p,\varepsilon}^\pm\to\lambda_{\mathrm{CW}}(\mathcal A)\)
    as \(\varepsilon\downarrow0\).
\end{theorem}

\begin{proof}
We adapt the scalar perturbation and comparison argument in
\cite[proof of Theorem~A, Steps~1--3]{WangZhang2026JMPA}.

Choose \(\varepsilon>0\) so small that
\(\omega-\gamma_0-d_i\chi_i(x)>2\varepsilon\) for all
\(x\in\overline\Omega\) and \(i\in\mathcal I_m\), and set
\[
    a_\varepsilon^-(x)
    :=\min\{-\varepsilon,\eta-2\varepsilon-g(x)\},
    \qquad
    a_\varepsilon^+(x):=a_\varepsilon^-(x)+3\varepsilon.
\]
Then \(-2\varepsilon\le a_\varepsilon^-\le-\varepsilon\) and
\(\varepsilon\le a_\varepsilon^+\le2\varepsilon\).
Define
\(F_{0,\varepsilon}^\pm(x,z):=F_0(x,z)+a_\varepsilon^\pm(x)z\) and
\(\mathcal A_\varepsilon^\pm:=\mathcal A+a_\varepsilon^\pm\operatorname{Id}_Y\).
The corresponding shifted maps are
\(G_{\varepsilon,x}^\pm:=G_x+a_\varepsilon^\pm(x)\operatorname{Id}_{\mathbb{R}^m}\) and
\(\mathcal G_\varepsilon^\pm:=\mathcal G+a_\varepsilon^\pm\operatorname{Id}_Y\).

The identity
\[
    F_{0,\varepsilon}^\pm(x,z)+(\gamma_0+2\varepsilon)z
    =F_0(x,z)+\gamma_0z+[a_\varepsilon^\pm(x)+2\varepsilon]z
\]
shows that \textup{(A2)}--\textup{(A3)} remain valid, with
constant \(\gamma_0+2\varepsilon\) and the same matrices \(P_x\).
The same \(\omega\) still satisfies \eqref{eq:admissible-positive-shift}.  Moreover,
\(\mathcal A_\varepsilon^-\le\mathcal A\le\mathcal A_\varepsilon^+\)
and \(\left\lVert \mathcal A_\varepsilon^\pm-\mathcal A\right\rVert_+\le2\varepsilon\).
By \eqref{eq:finite-dimensional-additive-cw-formula},
\begin{equation}\label{eq:comparison-pointwise-radii}
    r_{\mathrm B}(G_{\varepsilon,x}^\pm)
    =g(x)+a_\varepsilon^\pm(x).
\end{equation}
Now \(g+a_\varepsilon^-=\min\{g-\varepsilon,\eta-2\varepsilon\}\),
while \(a_\varepsilon^+=a_\varepsilon^-+3\varepsilon\).  Hence the two
pointwise radii attain their respective maxima
\(\eta-2\varepsilon\) and \(\eta+\varepsilon\) on the nonempty
relatively open set
\(\{x\in\overline\Omega:g(x)>\eta-\varepsilon\}\).
By \cref{lem:flat-maximum-eigenfunction}, \(\mathcal A_\varepsilon^\pm\) therefore
have principal eigenvalues \(\lambda_{p,\varepsilon}^\pm\).

Since
\(\mathcal A_\varepsilon^+
=\mathcal A_\varepsilon^-+3\varepsilon\operatorname{Id}_Y\), uniqueness of the
principal eigenvalue gives
\begin{equation}\label{eq:comparison-principal-eigenvalue-gap}
    \lambda_{p,\varepsilon}^+
    =\lambda_{p,\varepsilon}^-+3\varepsilon.
\end{equation}
Testing the comparison inequalities on the corresponding interior
eigenvectors yields
\[
    \lambda_{p,\varepsilon}^-
    \le\lambda_-^{\mathrm{int}}(\mathcal A)
    \le\lambda_-^{\mathrm{cone}}(\mathcal A)
    \le\lambda_+^{\mathrm{int}}(\mathcal A)
    \le\lambda_{p,\varepsilon}^+.
\]
Letting \(\varepsilon\downarrow0\) and using
\eqref{eq:comparison-principal-eigenvalue-gap} proves the asserted
Collatz--Wielandt characterization and convergence.
Finally, \eqref{eq:additive-cw-shift-relations} and the general lower and upper
spectral bounds for \(\mathcal A^{\,\omega}\) give
\(\lambda_{\mathrm{CW}}(\mathcal A)
=r_{\mathrm B}(\mathcal A^{\,\omega})-\omega\).
\end{proof}

\begin{theorem}
	\label{thm:nonlocal-principal-eigenvalue-criterion}
	Assume \textup{(A1)}--\textup{(A3)} hold.  Then \(\mathcal A\) has a
	principal eigenvalue if and only if
	\(\lambda_{\mathrm{CW}}(\mathcal A)>\lambda_{\mathrm{pt}}\), in which
	case \(\lambda_p(\mathcal A)=\lambda_{\mathrm{CW}}(\mathcal A)\).
\end{theorem}

\begin{proof}
For the linear counterpart, we refer to 
\cite[Lemma~A.1\textup{(ii)}]{WangZhang2026JMPA}.

If \(\lambda_{\mathrm{CW}}(\mathcal A)>\lambda_{\mathrm{pt}}\), then
\(\mu:=r_{\mathrm B}(\mathcal A^{\,\omega})
=\lambda_{\mathrm{CW}}(\mathcal A)+\omega>\eta
=r_{\mathrm B}(\mathcal G)\). Taking \(S=\mathcal G\) and \(C=\mathcal J\) in
\cref{lem:resolvent-principal-eigenvalue-construction}\textup{(ii)}
and using \cref{lem:function-space-resolvent}, we obtain
\(\phi\in Y_{++}\) such that \(\mathcal A^{\,\omega}\phi=\mu\phi\).  Thus
\(\mathcal A\phi=\lambda_{\mathrm{CW}}(\mathcal A)\phi\).

Conversely, let \(\mathcal A\phi=\lambda_p(\mathcal A)\phi\) with
\(\phi\in Y_{++}\).  The definitions and \cref{thm:nonlocal-cw-characterization} give
\(\lambda_p(\mathcal A)=\lambda_{\mathrm{CW}}(\mathcal A)\).
Put \(\mu:=\lambda_p(\mathcal A)+\omega\), and choose
\(x_0\in\overline\Omega\) with \(g(x_0)=\eta\).
Since \((\mathcal J\phi)(x_0)\gg0\) by
\eqref{eq:uniform-local-kernel-positivity}, the eigenvalue equation gives
\(G_{x_0}(\phi(x_0))
=\mu\phi(x_0)-(\mathcal J\phi)(x_0)\ll\mu\phi(x_0)\).
The finite-dimensional Collatz--Wielandt characterization yields
\[
    \eta=r_{\mathrm B}(G_{x_0})
    \le\max_{i\in\mathcal I_m}
       \frac{[G_{x_0}(\phi(x_0))]_i}{\phi_i(x_0)}
    <\mu.
\]
Thus \(\lambda_{\mathrm{pt}}=\eta-\omega
<\mu-\omega=\lambda_{\mathrm{CW}}(\mathcal A)\).
\end{proof}

\begin{remark}
The conclusions of
\cref{thm:nonlocal-cw-characterization,thm:nonlocal-principal-eigenvalue-criterion}
remain valid if \textup{(A3)} is replaced by the requirement that
\(\nu v-G_x(v)=h\) have a unique solution in \(\mathbb{R}_+^m\) for every
\(x\), \(\nu>g(x)\), and \(h\ge0\), with
\(h^{(1)}<h^{(2)}\) implying
\(\mathscr R_{x,\nu}h^{(1)}\ll\mathscr R_{x,\nu}h^{(2)}\).
Under \textup{(A2)}, uniqueness and monotone iteration also give
homogeneity and order preservation.  The scalar perturbations used
above preserve these properties by replacing \(\nu\) with
\(\nu-a_\varepsilon^\pm(x)\).
\end{remark}

The following example shows that \textup{(A1)}--\textup{(A2)} alone
do not ensure equality of the interior Collatz--Wielandt quantities.

\begin{example}\label{ex:reducible-cw-gap}
    Let \(m=2\), and choose \(0\le k\in C_c(\mathbb{R}^N)\) such that
    \(\int_{\mathbb{R}^N}k(\xi)\,\,\mathrm{d}\xi=1\) and \(k\equiv c>0\) on
    \(\overline\Omega-\overline\Omega\). Set \(a:=c|\Omega|\) and, for
    \(i=1,2\), let
    \[
    J_i(x,y):=k(x-y),\qquad \chi_i\equiv a,\qquad d_i>0.
    \]
    Thus \textup{(A1)} holds, with the Neumann-type loss coefficient. Take
    \[
    F_0(x,z):=\operatorname{diag}(b_1,b_2)z,
    \qquad b_1>b_2.
    \]
    Assumption \textup{(A2)} holds whenever
    \(\gamma_0\ge[-b_2]_+\), whereas \textup{(A3)} fails because the
    components are uncoupled.
    
    For \(u\in Y_+\), write
    \(\langle u_i\rangle:=|\Omega|^{-1}\int_\Omega u_i(y)\,\,\mathrm{d}y\).
    Then
    \[
    (\mathcal Au)_i(x)
    =ad_i\bigl(\langle u_i\rangle-u_i(x)\bigr)+b_i u_i(x),
    \qquad i=1,2.
    \]
    For the constant function \(u\equiv(1,1)^\top\), we have
    \(\mathcal Au\equiv(b_1,b_2)^\top\). Hence
    \(\lambda_-^{\mathrm{int}}(\mathcal A)\ge b_2\) and
    \(\lambda_+^{\mathrm{int}}(\mathcal A)\le b_1\).
    Conversely, let \(\mu\in\mathbb R\) and \(u\in Y_{++}\) satisfy
    \(\mathcal Au\ge\mu u\). At a maximum point
    \(x_2\in\overline\Omega\) of \(u_2\), we have
    \(\langle u_2\rangle\le u_2(x_2)\), so
    \(\mu u_2(x_2)
    \le ad_2\bigl(\langle u_2\rangle-u_2(x_2)\bigr)+b_2u_2(x_2)
    \le b_2u_2(x_2)\).
    Since \(u_2(x_2)>0\), it follows that \(\mu\le b_2\).
    Taking the supremum over all admissible \(\mu\), we obtain
    \(\lambda_-^{\mathrm{int}}(\mathcal A)\le b_2\).
    Similarly, if \(\beta\in\mathbb R\) and \(u\in Y_{++}\) satisfy
    \(\mathcal Au\le\beta u\), evaluating at a minimum point of \(u_1\)
    shows that \(\beta\ge b_1\). Taking the infimum over all admissible
    \(\beta\) yields \(\lambda_+^{\mathrm{int}}(\mathcal A)\ge b_1\).
    Therefore, \(\lambda_-^{\mathrm{int}}(\mathcal A)=b_2\) and
    \(\lambda_+^{\mathrm{int}}(\mathcal A)=b_1\).
    
    Finally, the constant function \(u\equiv(1,0)^\top\) satisfies
    \(\mathcal Au=b_1u\). Hence
    \(b_1\le\lambda_-^{\mathrm{cone}}(\mathcal A)
    \le\lambda_+^{\mathrm{int}}(\mathcal A)=b_1\), and therefore
    \[
    \lambda_-^{\mathrm{int}}(\mathcal A)=b_2
    <\lambda_-^{\mathrm{cone}}(\mathcal A)
    =\lambda_+^{\mathrm{int}}(\mathcal A)=b_1.
    \]
\end{example}

We now assume only \textup{(A1)}--\textup{(A2)}, allow nonunique
solutions for boundary data, and introduce a weaker assumption to replace
\textup{(A3)}.  For interior data, however,
\cref{lem:finite-dimensional-cw-resolvent} defines
\(\mathscr R^\circ_{x,\nu}h\in\mathbb{R}_{++}^m\) as the unique solution of
\(\nu v-G_x(v)=h\) for \(\nu>g(x)\) and \(h\gg0\). 

\begin{lemma}\label{lem:interior-resolvent-parameter-continuity}
Let \textup{(A2)} hold.  The map \(h\mapsto\mathscr R^\circ_{x,\nu}h\)
is order preserving and positively homogeneous for positive scalar
multiples.  Moreover, \((x,\nu,h)\mapsto\mathscr R^\circ_{x,\nu}h\)
is jointly continuous for \(x\in\overline\Omega\), \(\nu>g(x)\),
and \(h\in\mathbb{R}_{++}^m\).
\end{lemma}
\begin{proof}
    Order preservation and positive homogeneity follow from
    \cref{lem:finite-dimensional-cw-resolvent}.  Joint continuity follows
    from the argument in the proof of
    \cref{lem:irreducible-pointwise-resolvent}, since for \(h\gg0\) the
    limiting resolvent equation has a unique nonnegative solution by
    \cref{lem:finite-dimensional-cw-resolvent}.
\end{proof}

Using this interior resolvent, we now select the maximal nonnegative
solution for boundary data.

\begin{lemma}
\label{lem:maximal-cone-resolvent}
Let  \textup{(A2)} hold.  Fix \(x\in\overline\Omega\) and \(\nu>g(x)\).  Then for every
\(b\in\mathbb{R}_+^m\), the following statements are valid:
\begin{enumerate}[label=\textup{(\roman*)},itemsep=.35\baselineskip]
    \item The limit $\mathscr R^+_{x,\nu}b
        :=\lim_{\delta\downarrow0}\mathscr R^\circ_{x,\nu}(b+\delta\mathbf 1_m)$
    exists and is the maximal solution of \(\nu v-G_x(v)=b\).
    More precisely, for every \(v\in\mathbb{R}_+^m\),
    \begin{equation}\label{eq:maximal-resolvent-domination-property}
        \nu v-G_x(v)\le b
        \quad\Longrightarrow\quad
        v\le\mathscr R^+_{x,\nu}b.
    \end{equation}
    We call \(\mathscr R^+_{x,\nu}\) the \emph{maximal resolvent}. If \(b\in\mathbb{R}_{++}^m\), then
    \(\mathscr R^+_{x,\nu}b=\mathscr R^\circ_{x,\nu}b\).

    \item The map \(b\mapsto\mathscr R^+_{x,\nu}b\) is order
    preserving, positively homogeneous, and continuous on \(\mathbb{R}_+^m\).

    \item If \(g(x)<\nu_1<\nu_2\), then
    \(\mathscr R^+_{x,\nu_1}b\ge \mathscr R^+_{x,\nu_2}b\).
\end{enumerate}
\end{lemma}
\begin{proof}(i) For \(\delta>0\), set
\(v_\delta:=\mathscr R^\circ_{x,\nu}(b+\delta\mathbf 1_m)\).
By \cref{lem:interior-resolvent-parameter-continuity},
\(0\le v_{\delta_1}\le v_{\delta_2}
\le\mathscr R^\circ_{x,\nu}(b+\mathbf 1_m)\), 
\( \forall \,0<\delta_1\le\delta_2\le1\).
Hence the limit exists, and continuity of \(G_x\) gives
\(\nu\mathscr R^+_{x,\nu}b
-G_x(\mathscr R^+_{x,\nu}b)=b\).  If
\(\nu v-G_x(v)\le b\), then \(v\le v_\delta\) for every \(\delta>0\), by
\eqref{eq:finite-dimensional-resolvent-domination} with
\(h=b+\delta\mathbf 1_m\).  Letting \(\delta\downarrow0\), we obtain
\eqref{eq:maximal-resolvent-domination-property}.
If \(b\in\mathbb{R}_{++}^m\), the maximal solution satisfies
\(\nu\mathscr R^+_{x,\nu}b
=G_x(\mathscr R^+_{x,\nu}b)+b\gg0\).
Hence it belongs to \(\mathbb{R}_{++}^m\), and uniqueness in
\cref{lem:finite-dimensional-cw-resolvent} yields
\(\mathscr R^+_{x,\nu}b=\mathscr R^\circ_{x,\nu}b\). 

(ii) 
If \(b^{(1)}\le b^{(2)}\), applying
\eqref{eq:maximal-resolvent-domination-property} with
\(v=\mathscr R^+_{x,\nu}b^{(1)}\), we have
\(\mathscr R^+_{x,\nu}b^{(1)}
\le\mathscr R^+_{x,\nu}b^{(2)}\).  For
\(s>0\), an easy computation yields that
\[
    \mathscr R^+_{x,\nu}(sb)
    =\lim_{\delta\downarrow0}
       s\mathscr R^\circ_{x,\nu}
       \left(b+\frac{\delta}{s}\mathbf 1_m\right)
    =s\mathscr R^+_{x,\nu}b.
\]
For \(s=0\), the equality follows because \(\nu>g(x)\) rules out
a nonzero solution of \(\nu v-G_x(v)=0\).  
If
\(\{b_n\}\subset\mathbb{R}_+^m\) and \(b_n\to b\), then,
for every \(0<\varepsilon<1\) and all sufficiently large \(n\),
\[
    (1-\varepsilon)\mathscr R^+_{x,\nu}b
    \le\mathscr R^+_{x,\nu}b_n
    \le\mathscr R^\circ_{x,\nu}
      (b+\varepsilon\mathbf 1_m).
\]
Both bounds converge to \(\mathscr R^+_{x,\nu}b\) as
\(\varepsilon\downarrow0\), proving continuity.

(iii) For \(w=\mathscr R^+_{x,\nu_2}b\),
\(\nu_1w-G_x(w)=b-(\nu_2-\nu_1)w\le b\).
Applying \eqref{eq:maximal-resolvent-domination-property} with parameter
\(\nu_1\), we conclude that
\(w\le\mathscr R^+_{x,\nu_1}b\).
\end{proof}

Set
\[
    \Theta:=\left\{\vartheta\in C(\overline\Omega):
                         \vartheta(x)>g(x)\text{ for every }x\right\}.
\]
For \(\vartheta\in\Theta\) and \(f\in Y_+\), define
\begin{equation}\label{eq:maximal-resolvent-compact-map}
    (\widehat R_\vartheta f)(x)
    :=\mathscr R^+_{x,\vartheta(x)}f(x),
    \qquad
    K_\vartheta f:=\mathcal J(\widehat R_\vartheta f),
\end{equation}
where \(\mathcal J\) and \(\mathcal G\) are extended to bounded
nonnegative Borel functions by \eqref{eq:nonlocal-gain-operator}
and \((\mathcal Gu)(x)=G_x(u(x))\), respectively.

The properties in \cref{lem:maximal-resolvent-family-properties}
below ensure that \(K_\vartheta:Y_+\to Y_+\) is a continuous compact
map.  We replace \textup{(A3)} by the following assumption:
\begin{itemize}[topsep=.5\baselineskip]
    \item[\textup{(A3$'$)}] For every \(\vartheta\in\Theta\) with
    \(r_{\mathrm B}(K_\vartheta)=1\), there exists \(z\in Y_{++}\)
    such that \(K_\vartheta z=z\).
\end{itemize}

It is easy to see that assumption \textup{(A3)} implies \textup{(A3$'$)} by
\cref{lem:function-space-resolvent}\textup{(i)--(ii)}.  Further, 
\textup{(A3$'$)} is independent of the admissible shift. This is because 
replacing \(\omega\) by \(\omega'\) and \(\vartheta\) by
\(\vartheta+\omega'-\omega\) leaves the resolvent equation and
\(K_\vartheta\) unchanged.
For \(\varnothing\ne I\subset\mathcal I_m\), set
\[
    C_I:=\left\{z\in\mathbb{R}_+^m:z_j=0\text{ for }j\notin I\right\},
    \qquad
    C_I^\circ:=\left\{z\in C_I:z_i>0\text{ for every }i\in I\right\}.
\]

\begin{lemma}\label{lem:maximal-resolvent-family-properties}
Let \textup{(A1)}--\textup{(A2)} hold. Then the following statements are valid:
\begin{enumerate}[label=\textup{(\roman*)}]
    \item For every \(\vartheta\in\Theta\) and \(f\in Y_+\),
    \(\widehat R_\vartheta f\) is bounded and Borel measurable, and
    \(K_\vartheta:Y_+\to Y_+\) is bounded, continuous, compact,
    positively homogeneous, and order preserving.

    \item The map  $\vartheta\longmapsto r_{\mathrm B}(K_\vartheta)$
    is continuous from $\Theta$ to $[0,\infty)$ with respect to the uniform norm.
\end{enumerate}
\end{lemma}

\begin{proof}
We divide the proof into  three steps.

\emph{Step 1.} (Compactness of \(K_\vartheta\))\, 
The maximal solution exists by \cref{lem:maximal-cone-resolvent}.  For
\(\vartheta\in\Theta\) and \(f\in Y_+\),
\begin{equation}\label{eq:maximal-resolvent-identity}
    \vartheta\widehat R_\vartheta f
    -\mathcal G(\widehat R_\vartheta f)=f.
\end{equation}
For \(\delta>0\), set
\(u_\delta(x):=\mathscr R^\circ_{x,\vartheta(x)}
(f(x)+\delta\mathbf 1_m)\).
By \cref{lem:interior-resolvent-parameter-continuity}, \(u_\delta\) is continuous,
and \(u_\delta(x)\downarrow(\widehat R_\vartheta f)(x)\) for every
\(x\in\overline\Omega\).  The limit is
therefore upper semicontinuous and Borel measurable.

For \(0\le f\le M\mathbf 1_Y\), \(M>0\), order preservation and
homogeneity give
\[
    0\le(\widehat R_\vartheta f)(x)
    \le M\mathscr R^\circ_{x,\vartheta(x)}\mathbf 1_m.
\]
Joint continuity from \cref{lem:interior-resolvent-parameter-continuity}
bounds the right-hand side uniformly in \(x\), locally uniformly
in \(\vartheta\in\Theta\).  Thus \(\widehat R_\vartheta\) maps bounded
subsets of \(Y_+\) into uniformly bounded Borel functions.

Boundedness, homogeneity, and order preservation of \(K_\vartheta\)
follow from \cref{lem:maximal-cone-resolvent}.  The
integral \(\mathcal J(\widehat R_\vartheta f)\) is continuous because
the kernels are uniformly continuous and the Borel integrand is bounded.
If \(\{f_n\}\subset Y_+\) and \(f_n\to f\), then
the maximal resolvents converge pointwise by
\cref{lem:maximal-cone-resolvent}.  Their uniform bound and dominated convergence give
convergence in \(L^1(\Omega)\), and the uniform bound on the kernels then
implies that \(K_\vartheta f_n\to K_\vartheta f\) uniformly.  The images of
bounded sets are uniformly bounded and equicontinuous; hence
\(K_\vartheta\) is compact by the Arzel\`a--Ascoli theorem.  

\smallskip
\emph{Step 2.}   (Invariant-face reduction for nonnegative eigenvectors)\, 
For a nonempty \(I\subset\mathcal I_m\), set
\[
    Y_I:=\left\{u\in Y:u_j\equiv0\text{ for }j\notin I\right\},
    \qquad
    Y_{I,+}:=Y_I\cap Y_+,
    \qquad
    Y_{I,++}:=\operatorname{int}_{Y_I}(Y_{I,+}).
\]
Call \(C_I\) invariant if \(G_x(C_I)\subset C_I\) for every
\(x\in\overline\Omega\).  For an invariant \(C_I\), one has
\(r_{\mathrm B}(G_x|_{C_I})\le g(x)<\vartheta(x)\).

For \(f\in Y_{I,+}\), applying
\cref{lem:finite-dimensional-cw-resolvent,lem:maximal-cone-resolvent} on the
lower-dimensional cone \(C_I\) defines
\((\widehat R_{\vartheta,I}f)(x)\) as the maximal solution in \(C_I\)
of \(\vartheta(x)v-G_x(v)=f(x)\).
  Let \(\mathcal J_I\)
be the restriction of \(\mathcal J\) to
bounded Borel functions with values in \(C_I\).  Set
\(K_{\vartheta,I}:=\mathcal J_I\widehat R_{\vartheta,I}
:Y_{I,+}\to Y_{I,+}\) for \(\vartheta\in\Theta\).  Since every
solution in \(C_I\) is
also a solution in \(\mathbb{R}_+^m\), \cref{lem:maximal-cone-resolvent}\textup{(i)}
gives
\[
    \widehat R_\vartheta f\ge\widehat R_{\vartheta,I}f,
    \qquad
    K_\vartheta f\ge K_{\vartheta,I}f,
    \qquad f\in Y_{I,+}.
\]

\emph{Claim.}
If \(K_\vartheta z=rz\) for some \(\vartheta\in\Theta\),
\(r>0\), and \(0\ne z\in Y_+\), then, with
\(I:=\left\{i\in\mathcal I_m:z_i\not\equiv0\right\}\),
we have \(z\in Y_{I,++}\), \(C_I\) is invariant,
and \(K_{\vartheta,I}z=rz\).

To prove the claim, set \(u=\widehat R_\vartheta z\).  Since \(\mathcal Gu\ge0\), \eqref{eq:maximal-resolvent-identity} and
\(rz=K_\vartheta z=\mathcal Ju\) yield, for \(i\in I\),
\[
    u_i\ge \frac{z_i}{\left\lVert \vartheta\right\rVert_\infty},
    \qquad
    z_i(x)
    \ge\frac{d_i}{r\left\lVert \vartheta\right\rVert_\infty}
      \int_\Omega J_i(x,y)z_i(y)\,\,\mathrm{d} y.
\]
This inequality and the finite-cover argument in the proof of
\cref{lem:function-space-resolvent}\textup{(ii)} show that
\(\min_{x\in\overline\Omega}z_i(x)>0\) for every \(i\in I\).

For \(j\notin I\), \((\mathcal Ju)_j\equiv0\), so local kernel
positivity forces \(u_j=0\) almost everywhere.  Hence there is
\(\Omega_0\subset\Omega\) of full measure such that
\(u(x)\in C_I\) for every \(x\in\Omega_0\).
The set \(\Omega_0\) is dense in \(\overline\Omega\).  Given
\(x_0\in\overline\Omega\), choose a sequence
\(\{x_n\}\subset\Omega_0\) with \(x_n\to x_0\) and, using the bound in Step~1,
pass to a subsequence such that \(u(x_n)\to q\).  The lower bound above and continuity of \(z\) imply
\(q_i\ge z_i(x_0)/\left\lVert\vartheta\right\rVert_\infty>0\) for \(i\in I\).
Also, \(q_j=0\) for \(j\notin I\), since \(u(x_n)\in C_I\).
Hence \(q\in C_I^\circ\).  For \(j\notin I\), we can pass to the
limit in \eqref{eq:maximal-resolvent-identity} along \(x_n\to x_0\)
to obtain \([G_{x_0}(q)]_j=0\).  Every element of \(C_I\) is
bounded above by a positive multiple of \(q\), so order preservation
and homogeneity imply
\(G_{x_0}(C_I)\subset C_I\).  Thus \(C_I\) is invariant.

On \(\Omega_0\), \(u(x)\in C_I^\circ\) satisfies
\(\vartheta(x)u(x)-G_x(u(x))=z(x)\).  Because
\(z(x)\in C_I^\circ\), every
nonnegative solution \(v\in C_I\) satisfies
\(\vartheta(x)v=G_x(v)+z(x)\in C_I^\circ\), and hence belongs to
\(C_I^\circ\).  It is therefore unique by
\cref{lem:finite-dimensional-cw-resolvent}; hence
\(u=\widehat R_{\vartheta,I}z\) almost everywhere and
\(K_{\vartheta,I}z=rz\).
This proves the claim.

\smallskip
\emph{Step 3.} (Continuity of \(\vartheta\mapsto r_{\mathrm B}(K_\vartheta)\))\, 
Write
\(r(\vartheta):=r_{\mathrm B}(K_\vartheta)\).  By
\cref{lem:maximal-cone-resolvent}\textup{(iii)}, \(r\) is nonincreasing on
\(\Theta\) with respect to the pointwise order.
Fix \(\vartheta\in\Theta\), and set
\(c_\vartheta:=\min_{x\in\overline\Omega}
[\vartheta(x)-g(x)]>0\).

In this step, let \(0<\sigma<c_\vartheta/2\).
For fixed \(f\in Y_+\), \cref{lem:maximal-cone-resolvent}\textup{(i),(iii)}
shows that
\(\widehat R_{\vartheta-\sigma}f\) decreases pointwise as
\(\sigma\) decreases to zero.  Denote its pointwise limit by \(u\).
Writing \(u_\sigma:=\widehat R_{\vartheta-\sigma}f\), we have
\([\vartheta(x)-\sigma]u_\sigma(x)-G_x(u_\sigma(x))=f(x)\).
Letting \(\sigma\downarrow0\) gives
\(\vartheta(x)u(x)-G_x(u(x))=f(x)\).
It remains to show that \(u=\widehat R_\vartheta f\). Fix \(x\in\overline\Omega\), and let
\(q\in\mathbb{R}_+^m\) be any nonnegative solution of
\(\vartheta(x)q-G_x(q)=f(x)\).  Then
\([\vartheta(x)-\sigma]q-G_x(q)=f(x)-\sigma q\le f(x)\), so
\cref{lem:maximal-cone-resolvent}\textup{(i)} yields
\(q\le \mathscr R^+_{x,\vartheta(x)-\sigma}f(x)
=(\widehat R_{\vartheta-\sigma}f)(x)\).
Letting \(\sigma\downarrow0\), we obtain \(q\le u(x)\).  Thus \(u(x)\)
is the maximal solution at \(\vartheta(x)\), and hence
\(u=\widehat R_\vartheta f\).  The uniform bound from Step~1, dominated
convergence, and the uniform continuity of the kernels therefore give
\begin{equation}\label{equ:K:vartheta}
    \lim_{\sigma\downarrow0}
    \left\lVert K_{\vartheta-\sigma}f-K_\vartheta f\right\rVert_\infty=0.
\end{equation}

We next prove that
\(r(\vartheta-\sigma)\to r(\vartheta)\) as \(\sigma\downarrow0\).  By monotonicity, the limit
\(r_-:=\lim_{\sigma\downarrow0}r(\vartheta-\sigma)\) exists and
satisfies \(r_-\ge r(\vartheta)\).  If \(r_->0\), choose a sequence
\(\{\sigma_n\}\) with \(\sigma_n\downarrow0\).  Define
\(r_n:=r(\vartheta-\sigma_n)>0\); then
\(r_n\to r_-\).  Since each
\(K_{\vartheta-\sigma_n}\) is compact, continuous, order preserving,
and positively homogeneous, the nonlinear Krein--Rutman theorem
\cite[Corollary~4.6]{MN2010JFPTA} yields a sequence of normalized cone
eigenvectors \(\{\zeta_n\}\) satisfying
\(K_{\vartheta-\sigma_n}\zeta_n=r_n\zeta_n\) and
\(\left\lVert \zeta_n\right\rVert_\infty=1\).
Since
\(\vartheta(x)-\sigma_n-g(x)\ge c_\vartheta/2\), the boundedness argument
from Step~1 and the uniform continuity of the kernels show that
\(K_{\vartheta-\sigma_n}\zeta_n\) is uniformly bounded and equicontinuous.
Because \(r_n\to r_->0\), a subsequence of
\(\zeta_n=r_n^{-1}K_{\vartheta-\sigma_n}\zeta_n\) converges to some
\(\zeta\in Y_+\) with \(\left\lVert \zeta\right\rVert_\infty=1\).
For fixed \(\delta>0\) and all large \(n\), we have by monotonicity
\[
    K_\vartheta\zeta_n
    \le K_{\vartheta-\sigma_n}\zeta_n
    \le K_{\vartheta-\sigma_n}(\zeta+\delta\mathbf1_Y).
\]
For fixed \(\delta>0\), continuity of \(K_\vartheta\) and
\eqref{equ:K:vartheta} imply, as \(n\to\infty\),
\(K_\vartheta\zeta\le r_-\zeta
\le K_\vartheta(\zeta+\delta\mathbf1_Y)\).
Letting \(\delta\downarrow0\) and using the continuity of
\(K_\vartheta\), we obtain \(K_\vartheta\zeta=r_-\zeta\),
and hence \(r_-\le r(\vartheta)\).
The case \(r_-=0\) is immediate, so
\[
\lim_{\sigma\downarrow0}r(\vartheta-\sigma)=r(\vartheta).
\]

We then prove that
\(r(\vartheta+\sigma)\to r(\vartheta)\) as \(\sigma\downarrow0\).  For parameters above \(\vartheta\),
the limit \(r_+:=\lim_{\sigma\downarrow0}r(\vartheta+\sigma)\) exists
and satisfies \(r_+\le r(\vartheta)\).
If \(r(\vartheta)>0\), the nonlinear Krein--Rutman theorem yields \(0\ne z\in Y_+\) such that
\(K_\vartheta z=r(\vartheta)z\).  Set
\(I=\{i:z_i\not\equiv0\}\).  Applying the
Claim in Step~2, we have
\(z\in Y_{I,++}\), \(C_I\) is invariant, and
\(K_{\vartheta,I}z=r(\vartheta)z\).
Since \(z\in Y_{I,++}\) and
\(r_{\mathrm B}(G_x|_{C_I})\le g(x)<\vartheta(x)\), \cref{lem:interior-resolvent-parameter-continuity} and compactness of
\(\overline\Omega\) yield
\[
\lim_{\sigma\downarrow0}K_{\vartheta+\sigma,I}z
=r(\vartheta)z
\qquad\text{in }Y_I.
\]

Since \(K_{\vartheta+\sigma}z\ge K_{\vartheta+\sigma,I}z\) and \(z\in Y_{I,++}\),
\cref{lem:homogeneous-spectral-bounds}\textup{(i)} imply
\[
r(\vartheta+\sigma)
\ge
\min_{\substack{x\in\overline\Omega\\ i\in I}}
\frac{(K_{\vartheta+\sigma,I}z)_i(x)}{z_i(x)}
\longrightarrow r(\vartheta)
\qquad\text{as }\sigma\downarrow0.
\]
Hence \(r_+\ge r(\vartheta)\). If
\(r(\vartheta)=0\), the same conclusion
follows directly from monotonicity.  Hence
\[
\lim_{\sigma\downarrow0}r(\vartheta+\sigma)=r(\vartheta).
\]

Finally, if \(\{\vartheta_n\}\subset\Theta\) and
\(\vartheta_n\to\vartheta\) uniformly, then for every
sufficiently small \(\sigma>0\) and all large \(n\),
\(\vartheta-\sigma\le\vartheta_n\le\vartheta+\sigma\).  Monotonicity and
the two one-sided limits prove
\(r_{\mathrm B}(K_{\vartheta_n})\to r_{\mathrm B}(K_\vartheta)\).
\end{proof}

\begin{theorem}
	\label{thm:resolvent-positivity-extension}
	Assume that \textup{(A1)}--\textup{(A2)} and
	\textup{(A3$'$)} hold.  Then the following statements are valid:
	\begin{enumerate}[label=\textup{(\roman*)}]
		\item If \(g\equiv\eta\) on a nonempty relatively open subset of
		\(\overline\Omega\), the conclusion of \cref{lem:flat-maximum-eigenfunction}
		holds, with \(r_{\mathrm B}(\mathcal A^{\,\omega})>\eta\).
		
		\item The Collatz--Wielandt characterization and the approximation
		by principal eigenvalues in \cref{thm:nonlocal-cw-characterization} remain valid.
		
		\item The conclusions of \cref{thm:nonlocal-principal-eigenvalue-criterion} remain valid.
	\end{enumerate}
\end{theorem}

\begin{proof}
    \textup{(i)}
    We prove this part in two steps.
    
    \emph{Step 1.} (Choice of a coordinate face)\,
        Let \(U\subset\overline\Omega\) be a nonempty relatively open set
        on which \(g=\eta\). For every nonempty \(L\subset\mathcal I_m\), set
        \[
        F_L:=\left\{x\in U:
        \exists w\in C_L,\quad
        \left\lVert w\right\rVert_\infty=1,\quad
        G_x(w)=\eta w\right\}.
        \]
        Each \(F_L\) is relatively closed in \(U\), by joint continuity
        and compactness of
        \(\{w\in C_L:\left\lVert w\right\rVert_\infty=1\}\).
        The finite-dimensional spectral result recalled in
        \cref{sec:homogeneous-spectral-preliminaries} implies
        \(F_{\mathcal I_m}=U\).
        Choose a nonempty \(I\subset\mathcal I_m\) minimal under inclusion
        with \(\operatorname{int}_U F_I\ne\varnothing\), and set
        \[
        V:=\operatorname{int}_U F_I
        \setminus\bigcup_{\varnothing\ne L\subsetneq I}F_L.
        \]
        The sets removed are relatively closed in \(U\) and have empty
        interior by minimality of \(I\). Since there are finitely many,
        \(V\) is nonempty and relatively open in \(U\).
        Choose \(x_*\in V\cap\Omega\) and \(\sigma>0\) such that
        \(\overline{B(x_*,2\sigma)}\subset V\cap\Omega\) and
        \(4\sigma<r_J\), and set \(B_*:=\overline{B(x_*,\sigma)}\).

    \smallskip
    \emph{Step 2.} (Construction of an eigenvector)\,
    
    For each \(x\in B_*\subset F_I\), there is \(w\in C_I\) with
        \(\left\lVert w\right\rVert_\infty=1\) and \(G_x(w)=\eta w\).
        By the definition of \(V\), every such eigenvector satisfies
        \(w_i>0\) for all \(i\in I\).
        The set of all such pairs \((x,w)\) is compact, so there exists
        \(c_0>0\) such that \(w\ge c_0\mathbf1_I\) for every such pair,
        where the \(i\)-th component of \(\mathbf1_I\) is \(1\) if
        \(i\in I\) and \(0\) otherwise.

    We now repeat the cutoff estimate in the proof of
    \cref{lem:flat-maximum-eigenfunction}.
    For \(\mu>\eta\), set \(\vartheta_\mu(x)\equiv\mu\).
    Choose \(p\in C(\overline\Omega;[0,1])\) with \(p=1\) on \(B_*\) and
    \(\operatorname{supp}p\subset B(x_*,2\sigma)\), and set
    \(h=p\mathbf1_I\).
    For \(y\in B_*\), take a normalized eigenvector \(w\) as above.
    For every \(\alpha>0\),
    \[
    (\eta+\alpha)\frac{w}{\alpha}
    -G_y\left(\frac{w}{\alpha}\right)
    =w\le\mathbf1_I=h(y).
    \]
    By \cref{lem:maximal-cone-resolvent}\textup{(i)},
    \[
    [\widehat R_{\vartheta_{\eta+\alpha}}h](y)
    \ge\frac{w}{\alpha}
    \ge\frac{c_0}{\alpha}\mathbf1_I,
    \qquad y\in B_*.
    \]
    If \(x\in\operatorname{supp}p\) and \(y\in B_*\), then
    \(|x-y|<3\sigma<r_J\). Hence, for \(i\in I\),
    \[
    [K_{\vartheta_{\eta+\alpha}}h]_i(x)
    \ge\frac{d_i c_Jc_0|B_*|}{\alpha}
    \ge2\ge2h_i(x),
    \]
    provided \(0<\alpha\le d_{\min}c_Jc_0|B_*|/2\).
    Since \(h_i(x)=0\) when \(i\notin I\) or
    \(x\notin\operatorname{supp}p\), we have
    \(K_{\vartheta_{\eta+\alpha}}h\ge2h\).
    As \(h\ne0\), \cref{lem:homogeneous-spectral-bounds}\textup{(i)}
    implies \(r_{\mathrm B}(K_{\vartheta_{\eta+\alpha}})\ge2\).
    
    For \(\mu>\left\lVert\mathcal G\right\rVert_+\), taking norms in the
    maximal resolvent equation, we obtain
    \((\mu-\left\lVert\mathcal G\right\rVert_+)
    \left\lVert\widehat R_{\vartheta_\mu}f\right\rVert_\infty
    \le\left\lVert f\right\rVert_\infty\) for \(f\in Y_+\).
    Consequently,
    \(r_{\mathrm B}(K_{\vartheta_\mu})
    \le\left\lVert\mathcal J\right\rVert_+/
    (\mu-\left\lVert\mathcal G\right\rVert_+)\to0\)
    as \(\mu\to\infty\).
    Together with
    \cref{lem:maximal-resolvent-family-properties}\textup{(ii)},
    this yields \(\mu_*>\eta\) such that
    \(r_{\mathrm B}(K_{\vartheta_{\mu_*}})=1\).
    
    Under \textup{(A3$'$)}, there exists \(z\in Y_{++}\) with
    \(K_{\vartheta_{\mu_*}}z=z\).
    By \cref{lem:maximal-cone-resolvent}\textup{(i)}, the maximal and
    interior pointwise resolvents agree on \(z(x)\gg0\).
    By \cref{lem:interior-resolvent-parameter-continuity}, the function
    \(u\) defined by \(u(x):=\mathscr R^\circ_{x,\mu_*}z(x)\)
    belongs to \(Y_{++}\) and satisfies
    \(\mu_*u-\mathcal Gu=z=\mathcal Ju\), and hence
    \((\mathcal J+\mathcal G)u=\mu_*u\).
    Applying \cref{lem:homogeneous-spectral-bounds}\textup{(iii)},
    we conclude that
    \(\mu_*=r_{\mathrm B}(\mathcal J+\mathcal G)>\eta\).
    This proves part \textup{(i)}.

\medskip

\textup{(ii)}
Use \(a_\varepsilon^\pm\), \(\mathcal G_\varepsilon^\pm\), and
\(\mathcal A_\varepsilon^\pm\) from the proof of
\cref{thm:nonlocal-cw-characterization}; their construction and the pointwise-radius
calculation use only \textup{(A1)}--\textup{(A2)}.
For \(\vartheta\in C(\overline\Omega)\) with
\(\vartheta>g+a_\varepsilon^-\), the equation
\(\vartheta(x)v-[G_x(v)+a_\varepsilon^-(x)v]=b\)
is equivalent to
\([\vartheta(x)-a_\varepsilon^-(x)]v-G_x(v)=b\).
Replacing \(G_x(v)\) by \(G_x(v)+a_\varepsilon^-(x)v\)
in the definition of \(K_\vartheta\), we obtain
\(K_{\vartheta-a_\varepsilon^-}\), where
\(\vartheta-a_\varepsilon^-\in\Theta\).
Whenever this map has spectral radius \(1\),
\textup{(A3$'$)} for \(\mathcal A\) provides a fixed point in \(Y_{++}\).
Thus \(\mathcal A_\varepsilon^-\) satisfies \textup{(A3$'$)}.

By \textup{(i)}, there are \(\phi_\varepsilon\in Y_{++}\) and
\(\mu_\varepsilon^->\eta-2\varepsilon\) such that
\((\mathcal J+\mathcal G_\varepsilon^-)\phi_\varepsilon
=\mu_\varepsilon^-\phi_\varepsilon\).
Set \(\mu_\varepsilon^+:=\mu_\varepsilon^-+3\varepsilon\) and
\(\lambda_{p,\varepsilon}^\pm:=\mu_\varepsilon^\pm-\omega\).
Since \(\mathcal A_\varepsilon^+
=\mathcal A_\varepsilon^-+3\varepsilon\operatorname{Id}_Y\), the two comparison
operators share the interior eigenvector \(\phi_\varepsilon\).
Repeating the argument in the proof of
\cref{thm:nonlocal-cw-characterization}, we obtain all the conclusions in
\textup{(ii)}.  In particular, writing
\(\mu:=r_{\mathrm B}(\mathcal A^{\,\omega})\), we have
\(\mu_\varepsilon^\pm\to\mu
=\lambda_{\mathrm{CW}}(\mathcal A)+\omega\).

\medskip

\textup{(iii)}
Suppose that
\(\lambda_{\mathrm{CW}}(\mathcal A)>\lambda_{\mathrm{pt}}\), so
\(\mu>\eta\). Let \(\phi_\varepsilon\in Y_{++}\) be the eigenvector
from \textup{(ii)}, and set
\(\vartheta_\varepsilon:=\mu_\varepsilon^--a_\varepsilon^-\) and
\(z_\varepsilon:=\mathcal J\phi_\varepsilon\in Y_{++}\).
Since \(g+a_\varepsilon^-\le\eta-2\varepsilon<\mu_\varepsilon^-\),
we have \(\vartheta_\varepsilon\in\Theta\).
The eigenvalue equation and
\cref{lem:maximal-cone-resolvent}\textup{(i)} imply
\(\widehat R_{\vartheta_\varepsilon}z_\varepsilon=\phi_\varepsilon\),
and hence \(K_{\vartheta_\varepsilon}z_\varepsilon=z_\varepsilon\).
Thus \(r_{\mathrm B}(K_{\vartheta_\varepsilon})=1\) by
\cref{lem:homogeneous-spectral-bounds}\textup{(iii)}.
As \(\vartheta_\varepsilon\to\vartheta_\mu\) uniformly,
\cref{lem:maximal-resolvent-family-properties}\textup{(ii)} yields
\[
    r_{\mathrm B}(K_{\vartheta_\mu})
    =\lim_{\varepsilon\downarrow0}
       r_{\mathrm B}(K_{\vartheta_\varepsilon})=1.
\]
By \textup{(A3$'$)} and the argument at the end of \textup{(i)},
there exists \(u\in Y_{++}\) such that
\(\mathcal A^{\,\omega}u=\mu u\). Hence
\(\lambda_p(\mathcal A)=\mu-\omega=\lambda_{\mathrm{CW}}(\mathcal A)\).

The converse follows from the necessity argument in the proof of
\cref{thm:nonlocal-principal-eigenvalue-criterion}, which uses only
\textup{(A1)}--\textup{(A2)} and the Collatz--Wielandt identity
established in \textup{(ii)}.
\end{proof}

\section{Cooperative subhomogeneous systems}
\label{sec:nonlinear-threshold-applications}

We retain \(Y\), \(F_0\), and \(\mathcal A\) from
\cref{sec:nonlocal-homogeneous-spectral-theory} and study the existence of strongly positive equilibria and
threshold dynamics.
Let \(F:\overline\Omega\times\mathbb{R}_+^m\to\mathbb{R}^m\), with
\(F(x,z)=(f_1(x,z),\ldots,f_m(x,z))^\top\), and consider
\begin{equation}\label{eq:nonlinear-nonlocal-system}
    \partial_t u_i(x,t)
    =
    d_i\int_\Omega J_i(x,y)u_i(y,t)\,\,\mathrm{d} y
    -d_i\chi_i(x)u_i(x,t)
    +f_i(x,u(x,t)),
    \qquad i\in\mathcal I_m.
\end{equation}
Fix \(\overline u\in Y_{++}\), and set
\[
    \mathscr K_{\overline u}
    :=
    \left\{(x,z)\in\overline\Omega\times\mathbb{R}_+^m:
      0\le z\le\overline u(x)\right\}.
\]
For \(u\in[0,\overline u]_Y\), define the operator
\(\mathcal R:[0,\overline u]_Y\to Y\) componentwise by
\[
    (\mathcal Ru)_i(x)
    :=
    d_i\int_\Omega J_i(x,y)u_i(y)\,\,\mathrm{d} y
    -d_i\chi_i(x)u_i(x)
    +f_i(x,u(x)).
\]
The equilibria of \eqref{eq:nonlinear-nonlocal-system} in
\([0,\overline u]_Y\) are precisely the zeros of \(\mathcal R\).
We assume that 
\begin{itemize}[topsep=.5\baselineskip]
    \item[\textup{(H1)}]
    The map \(F\) is continuous on \(\mathscr K_{\overline u}\) and
    satisfies \(\left\lVert F(x,z)-F(x,z')\right\rVert_\infty
    \le L\left\lVert z-z'\right\rVert_\infty\) for some \(L>0\) and all
    \(0\le z,z'\le\overline u(x)\).  For every
    \((x,z)\in\mathscr K_{\overline u}\) with
    \(z\ne0\), the map \(F(x,\cdot)\) is continuously differentiable
    near \(z\) relative to \(\mathbb{R}_+^m\), and \(D_zF\) is jointly
    continuous and cooperative there.  Moreover, there is
    \(x_0\in\overline\Omega\) such that
    \(D_zF(x_0,z)\) is irreducible whenever
    \(0\ll z\le\overline u(x_0)\).

    \item[\textup{(H2)}]
    The map \(F\) is subhomogeneous on \(\mathscr K_{\overline u}\) in the sense that 
    \[
        F(x,\theta z)-\theta F(x,z)\in\mathbb{R}_+^m,
        \qquad
        x\in\overline\Omega,\quad
        0\ll z\le\overline u(x),\quad 0<\theta<1.
    \]
    Moreover, there exists
    \(x_1\in\overline\Omega\) such that
    \[
        F(x_1,\theta z)-\theta F(x_1,z)
        \in\mathbb{R}_+^m\setminus\{0\},
        \qquad
        0\ll z\le\overline u(x_1),\quad 0<\theta<1.
    \]

    \item[\textup{(H3)}]
    For every \(R>0\), uniformly for \(x\in\overline\Omega\) and
    \(z\in\mathbb{R}_+^m\) with \(\left\lVert z\right\rVert_\infty\le R\),
    \begin{equation}\label{eq:nonlinear-reaction-tangent}
        \frac{F(x,\rho z)}{\rho}\longrightarrow F_0(x,z)
        \qquad\text{as }\rho\downarrow0,
    \end{equation}
    where \(F_0\) is the homogeneous reaction map introduced in
    \cref{sec:nonlocal-homogeneous-spectral-theory}.

    \item[\textup{(H4)}]
    The function \(\overline u\) is an upper solution:
    \(\mathcal R\overline u\le0\).

\end{itemize}

The points \(x_0\) in \textup{(H1)} and \(x_1\) in \textup{(H2)} need
not coincide. Assumption \textup{(H3)} implies \(F(x,0)=F_0(x,0)=0\) and
\(\rho^{-1}\mathcal R(\rho u)\to\mathcal Au\) as \(\rho\downarrow0\),
uniformly for \(u\) in bounded subsets of \(Y_+\).

Let \(\Xi:=\overline\Omega\times\mathcal I_m\).  Identifying
\(u\in Y\) with \((x,i)\mapsto u_i(x)\) places \(Y\) in the setting
\(X=C(\Xi)\) of \cref{sec:abstract-monotone-iteration}.  We likewise identify
\(\widehat{Y}:=B_b(\overline\Omega;\mathbb{R}^m)\) with \(\widehat{X}=B_b(\Xi)\)
and use the corresponding order notation, with the supremum norm and
pointwise order.

The uniform Lipschitz bound in \textup{(H1)} permits a choice of
\(\gamma\ge0\), for instance \(\gamma=L\), such that
\(\partial_{z_i}f_i(x,z)\ge-\gamma\) for
\((x,z)\in\mathscr K_{\overline u}\), \(z\ne0\), and \(i\in\mathcal I_m\).
Set \(H(x,z):=F(x,z)+\gamma z\).  The mean-value formula on nonzero
segments and continuity at the origin show that \(H(x,\cdot)\) is
order preserving on \([0,\overline u(x)]\).  It is uniformly
Lipschitz there, with \(H(x,0)=0\), and hence is nonnegative.

Fix \(\omega>\gamma+\max_{i\in\mathcal I_m}d_i\left\lVert \chi_i\right\rVert_\infty\).
Define
\(Q_\omega:[0,\overline u]_Y\to Y\) by
\begin{equation}\label{eq:equilibrium-iteration-map}
    Q_\omega u:=u+\frac1\omega\mathcal Ru.
\end{equation}
Thus \(Q_\omega u=u\) is equivalent to \(\mathcal Ru=0\), while
\(u\le Q_\omega u\) and \(Q_\omega u\le u\) are equivalent to
\(\mathcal Ru\ge0\) and \(\mathcal Ru\le0\), respectively.

\begin{lemma}\label{lem:equilibrium-map-borel-extension}
Let  \textup{(A1)} and \textup{(H1)}--\textup{(H4)} hold.  Then \(F_0\) satisfies
\textup{(A2)} with \(\gamma_0=\gamma\).
Moreover, \(Q_\omega:[0,\overline u]_Y\to[0,\overline u]_Y\) is
continuous and order preserving, and admits a sequentially
order-continuous Borel extension
\(\widehat{Q}_\omega:[0,\overline u]_{\widehat{Y}}\to[0,\overline u]_{\widehat{Y}}\)
in the sense of \cref{def:sequential-borel-order-extension}.
In addition, \(F(x,z)\le F_0(x,z)\) on \(\mathscr K_{\overline u}\).
\end{lemma}
\begin{proof}
For \(0\le z\le z'\) and sufficiently small \(\rho>0\), both
\(\rho z\) and \(\rho z'\) lie in \([0,\overline u(x)]\).
Since \(0\le H(x,\rho z)\le H(x,\rho z')\), division by \(\rho\)
and \textup{(H3)} yield
\[
    0\le F_0(x,z)+\gamma z
    \le F_0(x,z')+\gamma z'.
\]

Uniform convergence in \textup{(H3)} makes \(F_0\) continuous.
Replacing \(\rho\) by \(c\rho\) gives
\(F_0(x,cz)=cF_0(x,z)\) for \(c>0\); the case \(c=0\) follows
from \(F_0(x,0)=0\).  Hence \textup{(A2)} holds.

For \(0\le z\le\overline u(x)\), set
\[
    \Gamma_\omega(x,z)
    :=z-\frac1\omega
      \operatorname{diag}\bigl(d_1\chi_1(x),\ldots,
        d_m\chi_m(x)\bigr)z
      +\frac1\omega F(x,z).
\]
Then \(\Gamma_\omega(x,\cdot)\) is order preserving.
For \(u\in[0,\overline u]_Y\),
\begin{equation}\label{eq:equilibrium-map-pointwise-form}
    (Q_\omega u)_i(x)
    =
    \frac{d_i}{\omega}
      \int_\Omega J_i(x,y)u_i(y)\,\,\mathrm{d} y
    +[\Gamma_\omega(x,u(x))]_i.
\end{equation}
The order preservation of \(\Gamma_\omega(x,\cdot)\) makes
\(Q_\omega\) order preserving, and continuity follows from continuity of the
integral operators and uniform continuity of \(F\) on
\(\mathscr K_{\overline u}\).  Since \(Q_\omega0=0\) and
\(Q_\omega\overline u\le\overline u\) by \textup{(H4)}, the order
interval is invariant.

For \(U\in[0,\overline u]_{\widehat{Y}}\),
\eqref{eq:equilibrium-map-pointwise-form} defines a bounded Borel function
\(\widehat{Q}_\omega U\). By order preservation,
\(0\le\widehat{Q}_\omega U\le Q_\omega\overline u\le\overline u\).
If \(U_n\to U\) pointwise in this interval, dominated convergence
and continuity of \(\Gamma_\omega(x,\cdot)\) yield
\(\widehat{Q}_\omega U_n\to\widehat{Q}_\omega U\) pointwise.
Together with order preservation, this proves sequential order continuity.

Finally, divide the first inequality in \textup{(H2)} by \(\theta\)
and use \textup{(H3)} as \(\theta\downarrow0\) to obtain
\(F(x,z)\le F_0(x,z)\) for \(0\ll z\le\overline u(x)\).
The continuity of \(F\) in \textup{(H1)} and that of \(F_0\) from
the argument above extend the inequality to
\(\mathscr K_{\overline u}\).
\end{proof}

We extend \(\mathcal R\) to \([0,\overline u]_{\widehat Y}\) by
\(\widehat{\mathcal R}U:=\omega(\widehat Q_\omega U-U)\).
The next lemma is a pointwise, lower-semicontinuous variant of
\cite[Theorem~3.1]{WangZhang2026JMPA}.

\begin{lemma}\label{lem:borel-strong-maximum-principle}
Assume that   \textup{(A1)} hold.  Let \(W\in\widehat{Y}_+\) be lower semicontinuous,
and let \(C(x)=(c_{ik}(x))\) be a bounded Borel cooperative matrix
that is irreducible at some \(x_0\in\overline\Omega\).  If, pointwise,
\begin{equation}\label{eq:borel-maximum-principle-inequality}
    d_i\int_\Omega J_i(x,y)W_i(y)\,\,\mathrm{d} y
    -d_i\chi_i(x)W_i(x)
    +\sum_{k=1}^m c_{ik}(x)W_k(x)\le0,
    \qquad i\in\mathcal I_m,
\end{equation}
then either \(W=0\) or \(W\in\widehat{Y}_{++}\).
\end{lemma}
\begin{proof}
    By cooperativity, \eqref{eq:borel-maximum-principle-inequality}
    and \cite[Lemma~3.1]{WangZhang2026JMPA} imply that
    \(W_i=0\) a.e. or \(W_i>0\) a.e. in \(\Omega\).
    In the first case, lower semicontinuity implies \(W_i\equiv0\).
    In the second, \(W_i\) attains its minimum on \(\overline\Omega\),
    and a zero minimum would contradict
    \eqref{eq:borel-maximum-principle-inequality} and \textup{(A1)}.
    Thus \(\min_{\overline\Omega}W_i>0\).

   If \(W\ne0\), then \(W(x_0)\ne0\) by the componentwise
   alternative above.  Evaluating
   \eqref{eq:borel-maximum-principle-inequality} at \(x_0\)
   and using irreducibility of \(C(x_0)\), we obtain
   \(W(x_0)\gg0\), and hence \(W\in\widehat{Y}_{++}\).
\end{proof}

\begin{lemma}\label{lem:equilibrium-map-strong-comparison}
Let \textup{(A1)} and \textup{(H1)}--\textup{(H4)} hold.
The map \(\widehat{Q}_\omega\) satisfies \textup{(PSC)}, as defined in \cref{def:pointwise-strong-comparison}, on every interval
\([a,\overline u]_{\widehat{Y}}\), where \(a\in Y_{++}\),
\(a\le Q_\omega a\), and \(a\le\overline u\).
\end{lemma}
\begin{proof}
We use the scaling argument in
\cite[Theorem~3.3]{WangZhang2026JMPA}.
Since \(a\le Q_\omega a\) and \(Q_\omega\overline u\le\overline u\),
order preservation makes \([a,\overline u]_{\widehat Y}\) invariant.
Let \(U,V\) be fixed points in this interval, with \(U\) lower
semicontinuous, \(V\) upper semicontinuous, and
\(U\ge\alpha V\) for some \(0<\alpha<1\).
Then \(W:=U-\alpha V\ge0\) is lower semicontinuous.

Define
\[
C(x)=(c_{ik}(x))
:=\int_0^1 D_zF\bigl(x,\alpha V(x)+sW(x)\bigr)\,\mathrm{d}s.
\]
Since the segment lies between \(\alpha a(x)\gg0\) and
\(\overline u(x)\), \textup{(H1)} ensures that \(C\) is bounded,
Borel measurable, and cooperative.
All Jacobians near \(x_0\) are irreducible,
so \(C(x_0)\) is irreducible.
The mean-value formula, the fixed-point equations, and
\textup{(H2)} yield
\[
\begin{aligned}
    &d_i\int_\Omega J_i(x,y)W_i(y)\,\mathrm{d}y
    -d_i\chi_i(x)W_i(x)
    +\sum_{k=1}^m c_{ik}(x)W_k(x)\\
    &\qquad=\alpha f_i(x,V(x))-f_i(x,\alpha V(x))\le0.
\end{aligned}
\]
By \textup{(H2)}, the right-hand side is strictly negative
at \(x_1\) for some component, so \(W\ne0\).
Thus \cref{lem:borel-strong-maximum-principle} implies
\(W\in\widehat Y_{++}\),  which yields that \textup{(PSC)} holds.
\end{proof}

\begin{proposition}\label{prop:positive-equilibrium-characterization}
Let  \textup{(A1)} and \textup{(H1)}--\textup{(H4)} hold. Then the  following
conditions are equivalent:
\begin{enumerate}[label=\textup{(\roman*)}]
    \item There exists \(p\in Y_{++}\), \(p\le\overline u\), with
    \(\mathcal Rp=0\).
    \item There exists \(a\in Y_{++}\), \(a\le\overline u\), with
    \(\mathcal Ra\gg0\).
    \item \(\lambda_-^{\mathrm{int}}(\mathcal A)>0\).
\end{enumerate}
When these conditions hold, there is a unique strongly positive
equilibrium \(u^*\) in \([0,\overline u]_Y\), and the strict lower
solution in \textup{(ii)} can be chosen with arbitrarily small norm.

  For every \(a\in Y_{++}\) with
\(a\le\overline u\) and \(\mathcal Ra\ge0\),
\[
    Q_\omega^n a\uparrow u^*,
    \qquad Q_\omega^n\overline u\downarrow u^*
    \quad\text{uniformly on }\overline\Omega,
\]
and \(u^*\) is the only fixed point of \(\widehat{Q}_\omega\) in
\([a,\overline u]_{\widehat{Y}}\).
\end{proposition}
\begin{proof}
    If \textup{(iii)} holds, choose \(\phi\in Y_{++}\) with
    \(\mathcal A\phi\gg0\). By \textup{(H3)}, for all sufficiently
    small \(\rho>0\), \(a:=\rho\phi\) satisfies \(a\le\overline u\)
    and \(\mathcal Ra\gg0\), proving \textup{(ii)} with arbitrarily
    small \(\lVert a\rVert_\infty\).
    Conversely, if \textup{(ii)} holds, then
    \(\mathcal Aa\ge\mathcal Ra\gg0\) by
    \cref{lem:equilibrium-map-borel-extension}, hence \textup{(iii)} holds.
    
    To prove that \textup{(i)} implies \textup{(ii)}, let \(p\in Y_{++}\)
    satisfy \(p\le\overline u\) and \(\mathcal Rp=0\).
    Fix \(0<\theta<1\) and set \(q:=\theta p\).
    By \textup{(H2)},
    \[
    h:=\mathcal Rq
    =F(\cdot,\theta p)-\theta F(\cdot,p)
    \in Y_+\setminus\{0\}.
    \]
    Since \(q,\overline u-q\gg0\), \textup{(H1)} ensures that
    \(\mathcal R\) is Fr\'echet differentiable at \(q\), with
    bounded derivative \(B:=D\mathcal R(q)\) given by
    \[
    (Bv)_i(x)
    =d_i\int_\Omega J_i(x,y)v_i(y)\,\mathrm{d}y
    -d_i\chi_i(x)v_i(x)
    +\sum_{k=1}^m
    \partial_{z_k}f_i(x,q(x))v_k(x).
    \]
    Moreover, \(B+\beta\operatorname{Id}_Y\) is positive for some
    \(\beta>0\). The resolvent shows that,
    for all sufficiently large \(\kappa>0\),
    \[
    w:=(\kappa\operatorname{Id}_Y-B)^{-1}h
    \in Y_+\setminus\{0\}.
    \]
    Since \((B-\kappa\operatorname{Id}_Y)w=-h\le0\),
    \cref{lem:borel-strong-maximum-principle} yields \(w\gg0\);
    the coefficient matrix is irreducible at \(x_0\) by
    \textup{(H1)}.
    For sufficiently small \(0<\varepsilon<1\),
    \(a:=q+\varepsilon w\le p\), and
    \[
    \mathcal Ra
    =h+\varepsilon Bw+o(\varepsilon)
    =(1-\varepsilon)h+\varepsilon\kappa w+o(\varepsilon)
    \gg0,
    \]
    where \(\lVert o(\varepsilon)\rVert_\infty/\varepsilon\to0\).
    This proves \textup{(ii)}.
    
    Let \(a\in Y_{++}\) satisfy \(a\le\overline u\) and
    \(\mathcal Ra\ge0\).
    By \cref{lem:equilibrium-map-borel-extension,lem:equilibrium-map-strong-comparison},
    the restriction of \(Q_\omega\) to \([a,\overline u]_Y\)
    satisfies the hypotheses of \cref{thm:borel-monotone-attraction}.
    Thus \(\widehat Q_\omega\) has a unique fixed point
    \(u^*\in[a,\overline u]_{\widehat Y}\), which belongs to \(Y\), and
    \[
    Q_\omega^n a\uparrow u^*,
    \qquad
    Q_\omega^n\overline u\downarrow u^*
    \quad\text{uniformly on }\overline\Omega.
    \]
    In particular, \textup{(ii)} implies \textup{(i)}.
    For any equilibrium \(p\in Y_{++}\) with \(p\le\overline u\),
    taking \(a=p\) shows that \(Q_\omega^n\overline u\to p\).
    Hence \(p=u^*\), proving uniqueness.
\end{proof}

Threshold dynamics for differentiable reactions were established in
\cite[Theorem~B and Remark~3.2]{WangZhang2026JMPA} and
\cite[Theorems~3.9--3.10 and Corollary~3.11]{LinYeZhao2026JDE}.
Here we allow a nonlinear tangent at zero and require irreducibility
and strict subhomogeneity at only one spatial point each,
with irreducibility imposed only at strictly positive states.

\begin{theorem}\label{thm:nonlinear-threshold-dynamics}
	Assume that \textup{(A1)} and \textup{(H1)}--\textup{(H4)} hold.  Then
	\eqref{eq:nonlinear-nonlocal-system} generates a continuous order-preserving
	semiflow \(\{\Phi_t\}_{t\ge0}\) on \([0,\overline u]_Y\), and the following statements are valid:
	\begin{enumerate}[label=\textup{(\roman*)}]
		\item 
The interval \([0,\overline u]_Y\) contains a strongly
        positive equilibrium if and only if
        \(\lambda_-^{\mathrm{int}}(\mathcal A)>0\).  In this case, that
        equilibrium \(u^*\) is unique among strongly positive equilibria
        in this interval,
        and \(\Phi_tu_0\to u^*\) in \(Y\) for every
        \(u_0\in[0,\overline u]_Y\) such that
        \(u_{0,i}\not\equiv0\) for each \(i\in\mathcal I_m\).

		Moreover, for every fixed \(a\in Y_{++}\) with
		\(a\le\overline u\),
		\[
		\sup_{u_0\in[a,\overline u]_Y}
		\left\lVert \Phi_tu_0-u^*\right\rVert_\infty\longrightarrow0.
		\]
		
		\item If \(\lambda_+^{\mathrm{int}}(\mathcal A)<0\), then \(0\) is
		the only equilibrium in \([0,\overline u]_Y\).  There are
		\(M\ge1\) and \(\sigma>0\), independent of the initial datum,
		such that
		\[
		\left\lVert \Phi_tu_0\right\rVert_\infty
		\le M\left\lVert u_0\right\rVert_\infty e^{-\sigma t},
		\qquad t\ge0,\quad u_0\in[0,\overline u]_Y.
		\]
	\end{enumerate}
\end{theorem}

\begin{proof}
    The operator \(\mathcal R\) is Lipschitz on \([0,\overline u]_Y\),
    and \(\mathcal R+\beta\operatorname{Id}_Y\) is order preserving
    there for sufficiently large \(\beta>0\).
    Since \(\mathcal R0=0\) and \(\mathcal R\overline u\le0\),
    standard existence, comparison, and continuation results
    \cite{MartinSmith1990TAMS} yield a continuous order-preserving
    semiflow on \([0,\overline u]_Y\).
    
    If \(w\in[0,\overline u]_Y\) satisfies \(\mathcal Rw\ge0\),
    comparison and the semiflow property show that \(\Phi_tw\)
    increases pointwise to a lower semicontinuous
    \(W\in[0,\overline u]_{\widehat Y}\).
    If \(\mathcal Rw\le0\), the orbit decreases pointwise to an
    upper semicontinuous limit \(W\).
    For fixed \(s>0\),
    \[
    \Phi_{t+s}w-\Phi_tw
    =\int_0^s\mathcal R(\Phi_{t+r}w)\,\mathrm{d}r.
    \]
    Passing to the pointwise limit as \(t\to\infty\) by dominated
    convergence, we obtain \(0=s\widehat{\mathcal R}W\).
    If \(W\) is continuous, Dini's theorem implies uniform convergence
    as \(t\to\infty\).
    
    \textup{(i)}
    The equilibrium characterization and uniqueness follow from
    \cref{prop:positive-equilibrium-characterization}.
    Assume \(\lambda_-^{\mathrm{int}}(\mathcal A)>0\), and fix
    \(u_0\in[0,\overline u]_Y\cap Y_{++}\).
    Choose \(0<\theta<1\) such that \(a:=\theta u^*\le u_0\).
    Then \(\mathcal Ra\ge0\) by \textup{(H2)}.
    The orbits from \(a\) and \(\overline u\) increase and decrease,
    respectively, to Borel equilibria in
    \([a,\overline u]_{\widehat Y}\).
    By the Borel uniqueness in
    \cref{prop:positive-equilibrium-characterization},
    both limits equal \(u^*\), and convergence is uniform by
    Dini's theorem.
    Since
    \(\Phi_ta\le\Phi_tu_0\le\Phi_t\overline u\),
    we conclude that \(\Phi_tu_0\to u^*\) in \(Y\).

    For \(u_0\in[0,\overline u]_Y\) with each component nontrivial,
    the bound \(f_i(x,z)\ge-\gamma z_i\), scalar comparison,
    \textup{(A1)}, and connectedness of \(\Omega\) imply
    \(\Phi_\tau u_0\in Y_{++}\) for every \(\tau>0\).
    For fixed \(a_0\in Y_{++}\) with \(a_0\le\overline u\),
    comparison yields
    \(\Phi_ta_0\le\Phi_tu_0\le\Phi_t\overline u\)
    for every \(u_0\in[a_0,\overline u]_Y\).
    Since \(\Phi_ta_0\) and \(\Phi_t\overline u\) converge uniformly
    to \(u^*\), the convergence is uniform over \([a_0,\overline u]_Y\).
    
    \textup{(ii)}
    Assume \(\lambda_+^{\mathrm{int}}(\mathcal A)<0\).
    Choose \(\phi\in Y_{++}\), \(\lVert\phi\rVert_\infty=1\),
    and \(\sigma>0\) such that
    \(\mathcal A\phi\le-\sigma\phi\).
    By \cref{lem:equilibrium-map-borel-extension},
    \(\mathcal Ru\le\mathcal Au\) on \([0,\overline u]_Y\), and
    \(\mathcal A+\omega\operatorname{Id}_Y\) is order preserving
    on \(Y_+\).
    Dividing the Lipschitz estimate in \textup{(H1)} at
    \(\rho z,\rho z'\) by \(\rho\) and taking
    \(\rho\downarrow0\) in \textup{(H3)}, we obtain
    \[
    \lVert F_0(x,z)-F_0(x,z')\rVert_\infty
    \le L\lVert z-z'\rVert_\infty,
    \qquad
    x\in\overline\Omega,\quad z,z'\in\mathbb R_+^m.
    \]
    Thus \(\mathcal A\) is Lipschitz on \(Y_+\), and the comparison
    principle holds for \(v_t=\mathcal Av\).
    Set
    \[
    M:=\left(
    \min_{x\in\overline\Omega,\,i\in\mathcal I_m}
    \phi_i(x)
    \right)^{-1}\ge1,
    \qquad
    C:=M\lVert u_0\rVert_\infty.
    \]
    Then \(u(t):=\Phi_tu_0\) satisfies
    \(u_t=\mathcal Ru\le\mathcal Au\), while homogeneity implies
    \(v_t=-\sigma v\ge\mathcal Av\) for
    \(v(t):=Ce^{-\sigma t}\phi\).
    Since \(u_0\le v(0)\), comparison gives
    \[
    0\le\Phi_tu_0\le Ce^{-\sigma t}\phi,
    \qquad t\ge0.
    \]
    Taking norms proves the exponential estimate.
    Any equilibrium must therefore be zero.
\end{proof}

\begin{example}[A reaction with a nonlinear tangent]
    \label{ex:nonlinear-tangent-model}
    Assume that \textup{(A1)} holds, let \(m\ge2\) and \(p,r>1\), and take
    \(M\in C(\overline\Omega;\mathbb R^{m\times m})\) cooperative and
    irreducible at every point. For positive continuous coefficients
    \(q_i\), \(\kappa_i\), and \(a_{ik}\), set
    \[
    H_{0,i}(x,z)
    :=q_i(x)\left(\sum_{k=1}^m a_{ik}(x)z_k^p\right)^{1/p},
    \qquad
    F_0(x,z):=M(x)z+H_0(x,z),
    \]
    and \(f_i(x,z):=[F_0(x,z)]_i-\kappa_i(x)z_i^r\).
    Then \(F_0\) is nonlinear. For all sufficiently large \(K\ge1\),
    the conclusions of \cref{thm:nonlinear-threshold-dynamics}
    hold on \([0,K\mathbf1_Y]_Y\), with
    \[
    \lambda_-^{\mathrm{int}}(\mathcal A)
    =\lambda_+^{\mathrm{int}}(\mathcal A)
    =\lambda_{\mathrm{CW}}(\mathcal A).
    \]
\end{example}

\begin{proof}
    Since \(H_0\) is nonnegative, order preserving, and homogeneous,
    the decomposition \(F_0(x,z)=M(x)z+H_0(x,z)\) verifies
    \textup{(A2)}--\textup{(A3)}.
    The map \(F\) is locally Lipschitz in \(z\), uniformly in \(x\),
    and \(D_zF\) is jointly continuous for \(z\ne0\), with
    off-diagonal entries dominating those of \(M(x)\).
    Thus \textup{(H1)} holds on every bounded order interval.
    
    For \(0<\theta<1\) and \(z\gg0\), homogeneity implies
    \[
    f_i(x,\theta z)-\theta f_i(x,z)
    =\kappa_i(x)(\theta-\theta^r)z_i^r>0,
    \]
    so \textup{(H2)} holds.
    Moreover,
    \[
    \rho^{-1}f_i(x,\rho z)
    =[F_0(x,z)]_i-\rho^{r-1}\kappa_i(x)z_i^r
    \longrightarrow [F_0(x,z)]_i
    \]
    uniformly for \(x\in\overline\Omega\) and bounded \(z\), proving
    \textup{(H3)}.
    
    Choose \(K\ge1\) sufficiently large that, for every \(x,i\),
    \[
    \kappa_i(x)K^{r-1}
    \ge d_i\left[
    \int_\Omega J_i(x,y)\,\mathrm{d}y-\chi_i(x)
    \right]+[F_0(x,\mathbf1_m)]_i.
    \]
    Then \(\overline u=K\mathbf1_Y\) satisfies
    \(\mathcal R\overline u\le0\), which is \textup{(H4)}.
    The conclusions follow from
    \cref{thm:nonlocal-cw-characterization,thm:nonlinear-threshold-dynamics}.
\end{proof}

The next result gives a sufficient condition for extinction.

\begin{proposition}\label{prop:critical-upper-test-extinction}
    Let  \textup{(A1)} and \textup{(H1)}--\textup{(H4)} hold.
    If there exists \(\phi\in Y_{++}\) such that
    \(\mathcal A\phi\le0\), then \(0\) is the only equilibrium in
    \([0,\overline u]_Y\), and
    \[
    \sup_{u_0\in[0,\overline u]_Y}
    \lVert\Phi_tu_0\rVert_\infty\longrightarrow0
    \qquad\text{as }t\to\infty.
    \]
\end{proposition}

\begin{proof}
    By \textup{(H4)} and the argument for monotone orbits in the
    proof of \cref{thm:nonlinear-threshold-dynamics},
    \(\Phi_t\overline u\downarrow V\) pointwise, where
    \(V\in[0,\overline u]_{\widehat Y}\) is upper semicontinuous
    and \(\widehat{\mathcal R}V=0\).
    
    Suppose \(V\ne0\). Set
    \[
    c:=\max_{x\in\overline\Omega,\,i\in\mathcal I_m}
    \frac{V_i(x)}{\phi_i(x)}>0,
    \qquad
    q:=\theta c\phi,
    \]
    where \(0<\theta<1\) is chosen so that
    \(q\le\tfrac12\overline u\).
    Then \(W:=q-\theta V\ge0\) is lower semicontinuous, with
    \(W_{i_*}(x_*)=0\) at a point attaining the maximum defining \(c\).
    By \cref{lem:equilibrium-map-borel-extension} and homogeneity,
    \(\mathcal Rq\le\mathcal Aq=\theta c\,\mathcal A\phi\le0\).
    The non-strict inequality in \textup{(H2)} extends to boundary
    states by continuity, so
    \(\widehat{\mathcal R}(\theta V)
    =F(\cdot,\theta V)-\theta F(\cdot,V)\ge0\).
    
    For \(0<s\le1\), set \(z_s:=\theta V+sW\).
    Since \(0\ll sq\le z_s\le q\le\tfrac12\overline u\),
    the Lipschitz bound in \textup{(H1)} implies
    \(\lVert D_zF(x,z_s(x))v\rVert_\infty
    \le L\lVert v\rVert_\infty\) for \(v\in\mathbb R^m\).
    Thus
    \[
    C(x)=(c_{ik}(x))
    :=\lim_{\varepsilon\downarrow0}
    \int_\varepsilon^1D_zF(x,z_s(x))\,\mathrm{d}s
    \]
    is a bounded Borel cooperative matrix.
    Each Jacobian at \(x_0\) is irreducible for \(s>0\),
    so \(C(x_0)\) is irreducible.
    The fundamental theorem of calculus on \([\varepsilon,1]\),
    followed by \(\varepsilon\downarrow0\), yields
    \(F(\cdot,q)-F(\cdot,\theta V)=CW\) pointwise.
    Consequently, \(\mathcal Rq\le0\le\widehat{\mathcal R}(\theta V)\)
    implies
    \[
    d_i\int_\Omega J_i(x,y)W_i(y)\,\mathrm{d}y
    -d_i\chi_i(x)W_i(x)
    +\sum_{k=1}^m c_{ik}(x)W_k(x)\le0.
    \]
    \Cref{lem:borel-strong-maximum-principle} and
    \(W_{i_*}(x_*)=0\) force \(W=0\).
    Hence \(V=c\phi\in Y_{++}\) and \(q=\theta V\).
    Since \(\widehat{\mathcal R}V=0\), \textup{(H2)} implies
    \((\mathcal Rq)(x_1)\in\mathbb R_+^m\setminus\{0\}\),
    contradicting \(\mathcal Rq\le0\).
    Therefore \(V=0\).
    
    Dini's theorem and comparison now imply
    \[
    \sup_{u_0\in[0,\overline u]_Y}
    \lVert\Phi_tu_0\rVert_\infty
    =\lVert\Phi_t\overline u\rVert_\infty
    \longrightarrow0.
    \]
    In particular, every equilibrium in this interval is zero.
\end{proof}

\begin{corollary}\label{cor:critical-principal-eigenfunction-extinction}
    Assume   \textup{(A1)}, \textup{(H1)}--\textup{(H4)}, and
    \textup{(A3$'$)} for the tangent.
    If \(\lambda_{\mathrm{CW}}(\mathcal A)=0>\lambda_{\mathrm{pt}}\),
    then every solution in \([0,\overline u]_Y\) converges uniformly
    to zero.
\end{corollary}

\begin{proof}
    By \cref{thm:resolvent-positivity-extension}\textup{(iii)},
    there exists \(\phi\in Y_{++}\) with \(\mathcal A\phi=0\).
    The conclusion follows from
    \cref{prop:critical-upper-test-extinction}.
\end{proof}

For differentiable reactions, the critical
case with  principal eigenvalue was considered in
\cite[Lemma~3.8(2) and Corollary~3.11(2)]{LinYeZhao2026JDE}.

\begin{example}[A critical orbit converging to a boundary equilibrium]
    \label{ex:critical-boundary-equilibrium-attraction}
    Let \(m=2\), take arbitrary \(d_1,d_2>0\), and use the kernels
    and loss coefficients \(\chi_i\equiv a\) from
    \cref{ex:reducible-cw-gap}. Define
    \[
    f_1(z):=\frac{z_2}{1+z_2}-(z_1-1)_+^2,
    \qquad
    f_2(z):=-\frac{z_2^2}{1+z_1}.
    \]
    Then the following statements hold.
    \begin{enumerate}[label=\textup{(\roman*)}]
        \item
        The reaction satisfies \textup{(H1)}--\textup{(H4)}
        with \(\overline u\equiv(2,1)^\top\), and
        \(F(\theta z)-\theta F(z)\gg0\) whenever
        \(z\gg0\) and \(0<\theta<1\).
        
        \item
        The tangent \(F_0(z)=(z_2,0)^\top\) satisfies
        \textup{(A2)} with \(\gamma_0=0\), and
        \[
        \lambda_-^{\mathrm{int}}(\mathcal A)
        =\lambda_+^{\mathrm{int}}(\mathcal A)=0.
        \]
        There is no \(\phi\in Y_{++}\) with
        \(\mathcal A\phi\le0\), and neither \textup{(A3)}
        nor \textup{(A3$'$)} holds.
        
        \item
        The face \(\{u_2\equiv0\}\) is invariant, and every constant
        \((s,0)^\top\), \(0\le s\le1\), is an equilibrium.
        For every constant initial datum
        \(u_0\equiv(1,y_0)^\top\), \(0<y_0\le1\),
        the solution belongs to \(Y_{++}\) at every finite time, but
        \[
        \Phi_tu_0\longrightarrow(1,0)^\top\ne0
        \qquad\text{in }Y.
        \]
    \end{enumerate}
\end{example}

\begin{proof}
    \textup{(i)}
    The reaction is \(C^1\) and cooperative, with both off-diagonal
    derivatives positive whenever \(z_2>0\), so \textup{(H1)} holds.
    For \(0<\theta<1\) and \(z\gg0\), convexity of
    \(s\mapsto(s-1)_+^2\) implies
    \begin{align*}
        f_1(\theta z)-\theta f_1(z)
        &\ge
        \frac{\theta(1-\theta)z_2^2}
        {(1+\theta z_2)(1+z_2)}>0,\\
        f_2(\theta z)-\theta f_2(z)
        &=
        \frac{\theta(1-\theta)z_2^2}
        {(1+z_1)(1+\theta z_1)}>0.
    \end{align*}
    Hence \textup{(H2)} holds in its componentwise strong form.
    The uniform limit
    \(\rho^{-1}F(\rho z)\to(z_2,0)^\top\) on bounded sets
    verifies \textup{(H3)}, while
    \(\mathcal R\overline u=F(2,1)=(-1/2,-1/3)^\top\ll0\)
    verifies \textup{(H4)}.
    
    \textup{(ii)}
    The tangent \(F_0(z)=(z_2,0)^\top\) satisfies
    \textup{(A2)} with \(\gamma_0=0\).
    Writing
    \(\langle v\rangle:=|\Omega|^{-1}\int_\Omega v(x)\,\mathrm{d}x\),
    we have
    \[
    (\mathcal Au)_1
    =ad_1(\langle u_1\rangle-u_1)+u_2,
    \qquad
    (\mathcal Au)_2
    =ad_2(\langle u_2\rangle-u_2).
    \]
    The constants \(\mathbf1_Y\) and
    \(u^\varepsilon\equiv(1,\varepsilon)^\top\) satisfy
    \(\mathcal A\mathbf1_Y\ge0\) and
    \(\mathcal Au^\varepsilon=(\varepsilon,0)^\top
    \le\varepsilon u^\varepsilon\).
    Thus
    \(0\le\lambda_-^{\mathrm{int}}(\mathcal A)
    \le\lambda_+^{\mathrm{int}}(\mathcal A)\le\varepsilon\)
    for every \(\varepsilon>0\), proving that \(\lambda_-^{\mathrm{int}}(\mathcal A)
    =\lambda_+^{\mathrm{int}}(\mathcal A)=0\).
    If \(\mathcal A\phi\le0\) for some \(\phi\in Y_{++}\),
    integration of the first component would imply
    \(0\ge\int_\Omega(\mathcal A\phi)_1\,\mathrm{d}x
    =\int_\Omega\phi_2\,\mathrm{d}x>0\), a contradiction.
    
    Take \(\vartheta\equiv\omega\), which belongs to \(\Theta\)
    because \(g=\omega-a\min\{d_1,d_2\}<\omega\). Then
    \[
    K_\vartheta h
    =\bigl(
    \langle h_1\rangle+(ad_2)^{-1}\langle h_2\rangle,
    \langle h_2\rangle
    \bigr)^\top.
    \]
    This map has spectral radius \(1\), but every fixed point
    has \(h_2\equiv0\).
    Hence \textup{(A3$'$)} fails, and so does \textup{(A3)}.
    
    \textup{(iii)}
    The invariant face and boundary equilibria follow from
    \(f_2(z_1,0)=0\) and \(F(s,0)=0\) for \(0\le s\le1\).
    For \(u_0\equiv(1,y_0)^\top\), the solution remains spatially
    constant; write \(\Phi_tu_0\equiv(\xi(t),\zeta(t))^\top\).
    The rectangle \([1,2]\times[0,1]\) is invariant, and on it
    \[
    \xi'=\frac{\zeta}{1+\zeta}-(\xi-1)^2,
    \qquad
    \zeta'=-\frac{\zeta^2}{1+\xi}.
    \]
    In particular,
    \(0<\zeta(t)\le(y_0^{-1}+t/3)^{-1}\to0\).
    Since \(\xi\ge1\), both components remain positive at every
    finite time.
    For every \(\varepsilon>0\), eventually
    \(\xi'\le\varepsilon^2-(\xi-1)^2\), so scalar comparison
    implies \(\limsup_{t\to\infty}\xi(t)\le1+\varepsilon\).
    Letting \(\varepsilon\downarrow0\) and using \(\xi\ge1\),
    we conclude that \(\xi(t)\to1\).
\end{proof}

    As \cref{ex:critical-boundary-equilibrium-attraction} shows,
    the hypotheses of this section allow convergence to nonzero
    boundary equilibria at the critical threshold.
    The critical extinction result in
    \cref{thm:abstract-complete-threshold-dynamics}
    assumes strong monotonicity of the Borel extension on the whole
    order interval, which excludes such equilibria.

\appendix

\section{Monotone iteration and global convergence}
\label{sec:abstract-monotone-iteration}

In this appendix, we establish the Borel monotone iteration theorem used in
\cref{sec:nonlinear-threshold-applications} and derive abstract threshold
criteria based on a homogeneous tangent at zero.
We also use the part metric to establish the existence and attractivity 
of strongly positive fixed points without assuming monotonicity.

Let \(\Xi\) be a nonempty compact Hausdorff space and set
\(X:=C(\Xi)\), equipped with
\(\left\lVert u\right\rVert_\infty:=\max_{\xi\in\Xi}|u(\xi)|\).
Write
\[
X_+:=\left\{u\in X:u\ge0\right\},
\qquad
X_{++}:=\operatorname{int}(X_+)
=\left\{u\in X:\min_{\xi\in\Xi}u(\xi)>0\right\}.
\]
The symbol \(\mathbf 1_X\) denotes the constant function \(1\).  To
include pointwise limits, let \(\widehat{X}:=B_b(\Xi)\), the space of
bounded Borel measurable functions on \(\Xi\), with the
supremum norm and pointwise order.  Let
\[
\widehat{X}_+:=\left\{u\in\widehat{X}:u\ge0\right\},
\qquad
\widehat{X}_{++}:=\operatorname{int}(\widehat{X}_+)
=\left\{u\in\widehat{X}:\inf_{\xi\in\Xi}u(\xi)>0\right\}.
\]
We write \(u<v\) when \(u\le v\) and \(u\ne v\), and \(u\ll v\) when
\(v-u\) belongs to the interior of the relevant positive cone.  
For \(Z\in\{X,\widehat{X}\}\) and \(a,b\in Z\) with \(a\le b\), write
\([a,b]_Z:=\left\{u\in Z:a\le u\le b\right\}\).

For \(D\subset Z\), a map \(Q:D\to Z\) is \emph{monotone} if
\(u\le v\) implies \(Qu\le Qv\), and \emph{strongly monotone} if
\(u<v\) implies \(Qu\ll Qv\), for \(u,v\in D\).
It is \emph{subhomogeneous} if \(Q(\theta u)\ge\theta Qu\) whenever
\(u,\theta u\in D\) and \(0<\theta<1\).
It is \emph{strictly} or \emph{strongly subhomogeneous} if, for
\(u\in D\cap Z_{++}\), \(\theta u\in D\), and \(0<\theta<1\),
the difference \(Q(\theta u)-\theta Qu\) belongs to
\(Z_+\setminus\{0\}\) or \(Z_{++}\), respectively.

\begin{definition}\label{def:sequential-borel-order-extension}
    Let \(a,b\in X\) with \(a\le b\).  A map
    \(Q:[a,b]_X\to[a,b]_X\)
    admits a \emph{sequentially order-continuous Borel extension} if there is a monotone
    map \(\widehat{Q}:[a,b]_{\widehat{X}}\to[a,b]_{\widehat{X}}\)
    with $\widehat{Q}|_{[a,b]_X}=Q$ such that
    for every monotone sequence
    \(\{u_n\}\subset[a,b]_{\widehat X}\) converging pointwise to \(u\),
    the sequence \(\{\widehat Q u_n\}\) converges pointwise to
    \(\widehat Q u\).
\end{definition}

\begin{definition}\label{def:pointwise-strong-comparison}
    Let \(a,b\in X\) satisfy \(0\ll a\le b\), and let
    \(\widehat{Q}:[a,b]_{\widehat{X}}\to[a,b]_{\widehat{X}}\) be monotone.  We say that
    \(\widehat{Q}\) satisfies the
    \emph{pointwise strong comparison condition}, abbreviated
    \textup{(PSC)}, on \([a,b]_{\widehat{X}}\) if the following implication holds
    for every lower semicontinuous fixed point \(U\) of \(\widehat{Q}\), every upper
    semicontinuous fixed point \(V\) of \(\widehat{Q}\), and every \(0<\alpha<1\):
    \begin{equation*}
        U\ge\alpha V
        \quad\Longrightarrow\quad
        U-\alpha V\in\widehat{X}_{++}.
    \end{equation*}
\end{definition}

Motivated by \cite{WangZhang2026JMPA}, we first establish the basic
monotone iteration theorem on an invariant order interval.
\begin{theorem}
    \label{thm:borel-monotone-attraction} 
Let \(a,b\in X\) satisfy \(0\ll a\le b\).  Assume that
    \(Q:[a,b]_X\to[a,b]_X\) has an extension \(\widehat Q\) as in
    \cref{def:sequential-borel-order-extension}, and that
    \(\widehat Q\) satisfies \textup{(PSC)}.
    Then \(\widehat Q\) has a unique fixed point in
    \([a,b]_{\widehat X}\), and this fixed point belongs to
    \([a,b]_X\subset X_{++}\).  Denoting it by \(p\), we have
    \(Q^n u\to p\) uniformly on \(\Xi\) for every \(u\in[a,b]_X\).
    More precisely, \(Q^n a\uparrow p\) and
    \(Q^n b\downarrow p\) uniformly on \(\Xi\).
\end{theorem}
\begin{proof}
We proceed with  two steps.
 
\emph{Step 1.}  (Pointwise limits)\, 
    Define the sequences $\{a_n\}$ and $\{b_n\}$ by
    $a_n:=Q^n a$ and $b_n:=Q^n b$.
    Because $Q([a,b]_X)\subset[a,b]_X$ and $Q$ is monotone,
    \(a\le Qa\) and \(Qb\le b\).
    Inductively,
    \begin{equation*}
        a\le a_n\le a_{n+1}\le b_{n+1}\le b_n\le b.
    \end{equation*}
    Hence the pointwise limits
    \[
    U_*(\xi):=\sup_n a_n(\xi),
    \qquad
    V^*(\xi):=\inf_n b_n(\xi)
    \]
    exist and satisfy \(a\le U_*\le V^*\le b\).  The function \(U_*\)
    is lower semicontinuous, while \(V^*\) is upper semicontinuous;
    both are bounded Borel functions.
    Therefore, \(\widehat Q U_*=U_*\) and
    \(\widehat Q V^*=V^*\) by sequential order continuity.

\smallskip
    \emph{Step 2.}  (Comparison and uniform convergence)\, 
    Let \(U\) be a lower semicontinuous fixed point and \(V\) an upper
    semicontinuous fixed point in \([a,b]_{\widehat{X}}\).  Since \(a\gg0\) and
    \(V\le b\), the set
    \(\Sigma(U,V):=\left\{\alpha\in(0,1]:U\ge\alpha V\right\}\)
    is nonempty because \(\alpha b\le a\le U\) for all sufficiently small
    \(\alpha>0\).  Set \(\alpha_*:=\sup\Sigma(U,V)\).
    By closedness, \(U\ge\alpha_*V\).  If
    \(\alpha_*<1\), \textup{(PSC)} provides
    \(\delta>0\) such that
    \(U\ge\alpha_*V+\delta\mathbf 1_X\).
    Since \(V\ge a\gg0\), one has
    \(C_V:=\left\lVert V\right\rVert_\infty>0\).  Choose
    \(\varepsilon:=\min\left\{\delta/C_V,(1-\alpha_*)/2\right\}>0\).
    Since \(0\le V\le C_V\mathbf 1_X\), we obtain
    \(U\ge(\alpha_*+\varepsilon)V\) with
    \(\alpha_*+\varepsilon\le1\),
    contradicting the definition of \(\alpha_*\).  Thus \(\alpha_*=1\) and
    \(U\ge V\).
    
    Applying this comparison to $U_*$ and $V^*$ and using $U_*\le V^*$,
    we obtain \(U_*=V^*=:p\) pointwise on \(\Xi\).
The common limit \(p\) is both lower and upper semicontinuous, and hence,
    \(p\in X\) and \(Qp=p\).  Dini's theorem yields uniform convergence
    of both sequences because \(\Xi\) is compact.

    For every \(U\in[a,b]_{\widehat X}\), we have
    \[
    Q^n a\le\widehat Q^n U\le Q^n b.
    \]
    Thus \(\widehat Q^n U\to p\) uniformly on \(\Xi\).
    This includes the asserted convergence on \([a,b]_X\)
        and shows that every Borel fixed point in
        \([a,b]_{\widehat X}\) equals \(p\).
\end{proof}

The following lemma provides a sufficient condition for
\textup{(PSC)} in terms of eventual strong subhomogeneity of the Borel
extension.
\begin{lemma}
    \label{lem:eventual-subhomogeneity-psc}
    Let \(a,b\in X\) satisfy \(0\ll a\le b\), and let
    \(\widehat{Q}:[0,b]_{\widehat{X}}\to[0,b]_{\widehat{X}}\) be monotone
    and satisfy \(\widehat Q a\ge a\). Suppose that for some
    integer \(k_0\ge1\), the iterate \(\widehat{Q}^{k_0}\) is strongly
    subhomogeneous at every point of \([a,b]_{\widehat{X}}\) in the sense that 
    \[
    \widehat{Q}^{k_0}(\alpha W)-\alpha\widehat{Q}^{k_0}W\in\widehat{X}_{++},
    \qquad
    W\in[a,b]_{\widehat{X}},\quad 0<\alpha<1.
    \]
Then \(\widehat{Q}\) satisfies \textup{(PSC)} on \([a,b]_{\widehat{X}}\).

\end{lemma}
\begin{proof}
 Monotonicity and \(\widehat Q a\ge a\) show that
    \([a,b]_{\widehat X}\) is invariant under \(\widehat Q\).
    Let $U$ be a lower semicontinuous fixed point, let $V$ be an upper
    semicontinuous fixed point, and suppose that $U\ge\alpha V$ for some
    $0<\alpha<1$. Since $U$ and $V$ are also fixed points of $\widehat{Q}^{k_0}$,
    monotonicity and strong subhomogeneity imply
    \[
    U=\widehat{Q}^{k_0}U
    \ge\widehat{Q}^{k_0}(\alpha V)
    \gg\alpha\widehat{Q}^{k_0}V
    =\alpha V.
    \]
    Hence $U-\alpha V\in\widehat{X}_{++}$, which is \textup{(PSC)}.
\end{proof}

\begin{lemma}
    \label{lem:square-strong-subhomogeneity}
    Let \(Q:X_{++}\to X_{++}\) be strongly monotone and strictly
    subhomogeneous.  Then \(Q^2\) is strongly subhomogeneous in the sense that for every
    \(u\in X_{++}\) and \(0<\theta<1\), one has
    \(Q^2(\theta u)-\theta Q^2 u\in X_{++}\).
\end{lemma}
\begin{proof}
    Fix \(u\in X_{++}\) and \(0<\theta<1\).  By strict subhomogeneity,
    \(Q(\theta u)>\theta Qu\).
    Strong monotonicity followed by subhomogeneity shows that
    \begin{equation*}
        Q^2(\theta u)\gg Q(\theta Qu)\ge\theta Q^2 u.
    \end{equation*}
    Thus, $Q^2$ is strongly subhomogeneous.
\end{proof}

Assume the other hypotheses of \cref{lem:eventual-subhomogeneity-psc} hold.  For
\(k_0=1\), the hypothesis is strong subhomogeneity of \(\widehat{Q}\).
If \(\widehat{Q}\) is strictly subhomogeneous and strongly monotone on
\([0,b]_{\widehat{X}}\), then \(\widehat{Q}^2\) is strongly subhomogeneous on
\([a,b]_{\widehat{X}}\) by the same argument as in
\cref{lem:square-strong-subhomogeneity}.
We next relate the dynamics of \(Q\) to its behavior near zero.

\begin{definition}\label{def:homogeneous-tangent-map}
    Let \(Z\in\{X,\widehat{X}\}\), and let \(D\) be either \(Z_+\) or an
    order interval
    \([0,b]_Z\) with \(b\in Z_{++}\).  Let
    \(Q:D\to D\) be continuous and monotone, with \(Q(0)=0\).
    We say that \(Q\) admits a \emph{homogeneous tangent at zero} if there
    exists a map \(T_Q:Z_+\to Z_+\) such that
    \begin{equation*}
        \frac{Q(\rho u)}{\rho}
        \longrightarrow T_Q u
        \quad\text{in }Z,
        \qquad\rho\downarrow0,
    \end{equation*}
    uniformly on every bounded subset of \(Z_+\).  When
    \(D=[0,b]_Z\), the expression is defined for all sufficiently small
    \(\rho\), uniformly on each bounded subset. If \(Q\) is Fr\'echet differentiable at \(0\), then it admits
    the homogeneous tangent \(T_Q=DQ(0)|_{Z_+}\).
\end{definition}

\begin{proposition}\label{prop:homogeneous-tangent-threshold-criteria}
    Let \(Z\in\{X,\widehat{X}\}\), and let \(Q:D\to D\) admit the
    homogeneous tangent \(T_Q\) at zero.
    Then \(T_Q:Z_+\to Z_+\) is bounded, continuous, order preserving,
    and positively homogeneous, and the following statements are valid:
    \begin{enumerate}[label=\textup{(\roman*)}]
        \item Assume that \(Qu\le T_Q u\) for every \(u\in D\).  This
        holds, in particular, if \(Q\) is subhomogeneous.  If
        \(r_{\mathrm B}(T_Q)<1\), then there exists
        \(\tau\in(0,1)\) such that, for every \(u\in D\) and
        \(\psi\in Z_{++}\), there is \(C=C(u,\psi)>0\) satisfying
        \begin{equation*}
            0\le Q^n u\le C\tau^n\psi,
            \qquad n\ge0.
        \end{equation*}
        In particular, \(Q^n u\to0\) for every \(u\in D\).  The same
        conclusion holds if
        \(\operatorname{cw}_+^{\mathrm{int}}(T_Q)<1\).
        \item If \(\operatorname{cw}_-^{\mathrm{int}}(T_Q)>1\), then there are
        elements \(a\in D\cap Z_{++}\) of arbitrarily small norm such that
        \(Qa\gg a\).
    \end{enumerate}
\end{proposition}
\begin{proof}
   Order preservation of \(T_Q\) follows by passing to the limit in
        \(Q(\rho u)/\rho\le Q(\rho v)/\rho\) for \(u\le v\).
        Substituting \(\sigma=c\rho\), we obtain
        \(T_Q(cu)=cT_Q u\) for \(c>0\), and \(T_Q(0)=0\).
        Uniform convergence on bounded subsets ensures continuity, while
        \(0\le T_Q u\le\left\lVert u\right\rVert_\infty T_Q(\mathbf 1_X)\)
        proves boundedness.

    \textup{(i)}
    If \(Q\) is subhomogeneous, then, for \(u\in D\) and \(0<\rho<1\),
    \(Q(\rho u)/\rho\ge Qu\).
    Letting \(\rho\downarrow0\) proves \(Qu\le T_Q u\).
    
    Choose \(\tau\in(r_{\mathrm B}(T_Q),1)\).
    By the definition of the Bonsall spectral radius, there is \(M>0\)
    such that \(\left\lVert (T_Q)^n\right\rVert_+\le M\tau^n\)
    for every \(n\ge0\).
        Since \(Qu\le T_Q u\) and \(T_Q\) preserves order,
        \(0\le Q^n u\le(T_Q)^n u\) by induction.
    For \(\psi\in Z_{++}\), set
    \(m_\psi:=\inf_{\xi\in\Xi}\psi(\xi)>0\).
    Since \(v\le m_\psi^{-1}\left\lVert v\right\rVert_\infty\psi\)
    for every \(v\in Z_+\),
    \[
    0\le Q^n u
    \le (T_Q)^n u
    \le M m_\psi^{-1}\left\lVert u\right\rVert_\infty\tau^n\psi,
    \qquad n\ge0.
    \]
    For \(u\ne0\), take
    \(C=M m_\psi^{-1}\left\lVert u\right\rVert_\infty\);
    the case \(u=0\) is immediate.
    Hence \(Q^n u\to0\).
    Since
    \(r_{\mathrm B}(T_Q)\le\operatorname{cw}_+^{\mathrm{int}}(T_Q)\),
    the same conclusion holds when
    \(\operatorname{cw}_+^{\mathrm{int}}(T_Q)<1\).
    
    \textup{(ii)}
    The inequality \(\operatorname{cw}_-^{\mathrm{int}}(T_Q)>1\)
    provides \(\phi\in Z_{++}\) and \(\gamma>1\) such that
    \(T_Q\phi\ge\gamma\phi\).
    Since \(T_Q\phi-\phi\ge(\gamma-1)\phi\gg0\) and
        \(Q(\rho\phi)/\rho\to T_Q\phi\) in \(Z\),
        \(Q(\rho\phi)\gg\rho\phi\) for all sufficiently small \(\rho>0\).
        Taking \(a:=\rho\phi\in D\) proves \textup{(ii)}.
\end{proof}

When \(T_Q\) is subadditive,
\(r_{\mathrm B}(T_Q)=\operatorname{cw}_+^{\mathrm{int}}(T_Q)\), so the
condition \(r_{\mathrm B}(T_Q)<1\) in
\cref{prop:homogeneous-tangent-threshold-criteria}\textup{(i)} is equivalent to
\(\operatorname{cw}_+^{\mathrm{int}}(T_Q)<1\).  By contrast, the lower
equality
$\operatorname{cw}_-^{\mathrm{int}}(T_Q)=r_{\mathrm B}(T_Q)$ generally
requires additional assumptions.  

\begin{lemma}
    \label{lem:critical-fixed-point-exclusion}
    Let \(Z\in\{X,\widehat{X}\}\), and let \(D\) be either \(Z_+\) or an
    order interval
    \([0,b]_Z\) with \(b\in Z_{++}\).  Assume  that
     \(Q:D\to D\) admits a homogeneous tangent
    \(T_Q:Z_+\to Z_+\) at zero,  and  \(Q\) is
    strongly subhomogeneous on \(D\cap Z_{++}\).  Then
    \begin{equation}\label{eq:tangent-map-strict-gap}
        T_Q u-Qu\in Z_{++},
        \qquad u\in D\cap Z_{++}.
    \end{equation}
    If \(Q\) has a fixed point in \(D\cap Z_{++}\), then
    \(r_{\mathrm B}(T_Q)>1\).  Thus, \(Q\) has no fixed point in
    \(D\cap Z_{++}\) when \(r_{\mathrm B}(T_Q)\le1\).
\end{lemma}
\begin{proof}
        Fix \(u\in D\cap Z_{++}\). By strong subhomogeneity at \(u/2\),
        \(Q(\rho u)/\rho\ge2Q(u/2)\) for \(0<\rho<1/2\).
        Passing to the limit and using strong subhomogeneity at \(u\),
        we obtain \(T_Q u\ge2Q(u/2)\gg Qu\).
        If \(p\in D\cap Z_{++}\) satisfies \(Qp=p\), then
        \(T_Q p-p\gg0\). Hence \(T_Q p\ge(1+\varepsilon)p\)
        for some \(\varepsilon>0\), and
    \cref{lem:homogeneous-spectral-bounds}\textup{(i)} yields
    \(r_{\mathrm B}(T_Q)\ge1+\varepsilon>1\).
\end{proof}

The subsequent result  combines these results under assumptions on the
Borel extension.

\begin{theorem}\label{thm:abstract-complete-threshold-dynamics}
Let \(b\in X_{++}\), and let
\(Q:[0,b]_X\to[0,b]_X\) satisfy \(Q0=0\) and admit a
sequentially order-continuous Borel extension
\(\widehat Q:[0,b]_{\widehat X}\to[0,b]_{\widehat X}\).
Assume that \(\widehat Q\) is continuous and strongly monotone on
\([0,b]_{\widehat X}\), is strongly subhomogeneous on
\([0,b]_{\widehat X}\cap\widehat X_{++}\), and admits a homogeneous
tangent \(\widehat T:\widehat X_+\to\widehat X_+\), and that
 \(T_Q:=\widehat T|_{X_+}\) satisfies 
\(\operatorname{cw}_-^{\mathrm{int}}(T_Q)=r_{\mathrm B}(T_Q)=:r\).
Then the following alternatives hold true:
\begin{enumerate}[label=\textup{(\roman*)}]
    \item If \(r<1\), every orbit converges geometrically to zero:
    there exists \(\tau\in(0,1)\) such that, for every
    \(u\in[0,b]_X\) and \(\psi\in X_{++}\), one has
    \(0\le Q^n u\le C(u,\psi)\tau^n\psi\) for all \(n\ge0\).
    
    \item If \(r=1\), then \(Q^n u\to0\) uniformly for every
    \(u\in[0,b]_X\).
    
    \item If \(r>1\), then \(Q\) has a unique nonzero fixed point
    \(p\in(0,b]_X\cap X_{++}\), and
    \(Q^n u\to p\) uniformly for every
    \(0\ne u\in[0,b]_X\).
\end{enumerate}
\end{theorem}

\begin{proof}
    Since \(Q\) is the restriction of \(\widehat Q\) to
    \([0,b]_X\), it is continuous and monotone.
    It is easy to see that \(Q\) is subhomogeneous on \([0,b]_X\).
    Since \(X\) is closed in \(\widehat X\), the
    tangent limit shows that \(T_Q\) maps \(X_+\) into \(X_+\) and
    is the homogeneous tangent of \(Q\).
    Order preservation and the supremum norm imply
    \[
        \left\lVert\widehat T^{\,n}\right\rVert_+
        =\left\lVert\widehat T^{\,n}\mathbf1_X\right\rVert_\infty
        =\left\lVert T_Q^{\,n}\mathbf1_X\right\rVert_\infty
        =\left\lVert T_Q^{\,n}\right\rVert_+,
        \qquad n\ge1.
    \]
    Hence \(r_{\mathrm B}(\widehat T)=r_{\mathrm B}(T_Q)=r\).

    \textup{(i)} For \(r<1\), the conclusion follows from
    \cref{prop:homogeneous-tangent-threshold-criteria}\textup{(i)}.
    
    \textup{(ii)}
    Suppose \(r=1\), and define \(b_n:=Q^n b\).
    Since \(Qb\le b\), monotonicity implies \(b_n\downarrow V\)
    pointwise for some upper semicontinuous
    \(V\in[0,b]_{\widehat X}\).
    Sequential order continuity yields \(\widehat QV=V\).
    If \(V\ne0\), then
    \(V=\widehat QV\gg\widehat Q0=0\) by strong monotonicity.
        By \cref{lem:critical-fixed-point-exclusion},
        this would imply \(r_{\mathrm B}(\widehat T)>1\),
    contradicting \(r=1\).
    Hence \(V=0\).
    The convergence \(b_n\to0\) is uniform by Dini's theorem, and
    \(0\le Q^n u\le b_n\) proves \textup{(ii)}.
    
        \textup{(iii)}
        Suppose \(r>1\). Since
        \(\operatorname{cw}_-^{\mathrm{int}}(T_Q)=r\),
        \cref{prop:homogeneous-tangent-threshold-criteria}\textup{(ii)}
        provides \(a\in[0,b]_X\cap X_{++}\) of arbitrarily small norm
        with \(Qa\gg a\).
        Fix one such \(a\).
        The interval \([a,b]_{\widehat X}\) is invariant,
        and \textup{(PSC)} holds by
        \cref{lem:eventual-subhomogeneity-psc}.
        Thus \cref{thm:borel-monotone-attraction} yields a fixed point
        \(p\in[a,b]_X\) with
        \(Q^n a\uparrow p\) and \(Q^n b\downarrow p\) uniformly.
        
        For \(0\ne u\in[0,b]_X\), \(Qu\gg0\) by strong monotonicity.
        Choose \(0<\theta<1\) such that \(\theta a\le Qu\).
        Since \(Q(\theta a)\ge\theta Qa\gg\theta a\),
        the same theorem on \([\theta a,b]_X\) implies
        \(Q^n(\theta a)\to p\), since \(Q^n b\to p\).
        Comparison then gives
        \(Q^n(\theta a)\le Q^{n+1}u\le Q^n b\), hence \(Q^n u\to p\).
        Every nonzero fixed point must therefore equal \(p\).
\end{proof}

Next, we  use  the powerful tool of part matric  to study the existence and global
attractivity of strongly positive fixed points for a class of continuous maps 
without assuming  monotonicity.

    For \(u,v\in X_{++}\), define the part metric
    \cite{Thompson1963PAMS,LemmensNussbaum2012} by
\[
d_T(u,v):=\inf\left\{r\ge0:e^{-r}u\le v\le e^ru\right\}.
\]
On \(X_{++}\), it has the equivalent expression
\(d_T(u,v)=\left\lVert\log u-\log v\right\rVert_\infty\).

The metric \(d_T\) is continuous in the norm topology on
\(X_{++}\times X_{++}\).  Let $Q$ be a continuous map from  $X_+$ to $X_+$.
Write \(\mathcal O_Q(u):=\{Q^n u:n\ge0\}\) for the forward orbit of
\(u\) under \(Q\), and set
\[
    \omega_Q(u):=\left\{v\in X_+:Q^{n_j}u\to v
        \text{ for some sequence }n_j\to\infty\right\}.
\]
In the following, the compactness and convergence are in the sense of  the norm topology of \(X\).

\begin{theorem}\label{thm:part-metric-relative-attraction}
    Let \(Q:X_{++}\to X_{++}\) be continuous, and let
    \(p\in X_{++}\) be a fixed point of $Q$. Assume that
    \begin{enumerate}[label=\textup{(P\arabic*)}]
        \item \(d_T(Qu,p)\le d_T(u,p)\) for every \(u\in X_{++}\);
        \item there exists an integer \(k_0\ge1\) such that
        \(d_T(Q^{k_0}u,p)<d_T(u,p)\) for every
        \(u\in X_{++}\setminus\{p\}\).
    \end{enumerate}
    Then \(p\) is the only fixed point in \(X_{++}\), and
    \(Q^n u\to p\) for every \(u\in X_{++}\) with
    \(\mathcal O_Q(u)\) being precompact.

    If, in place of \textup{(P2)}, there exist an integer \(k_0\ge1\)
    and a continuous function
    \(\sigma:[0,\infty)\to[0,\infty)\), with \(\sigma(0)=0\) and
    \(\sigma(r)<r\) for \(r>0\), such that
    \begin{equation}\label{eq:uniform-part-metric-contraction}
        d_T(Q^{k_0}u,p)\le\sigma\bigl(d_T(u,p)\bigr),
        \qquad u\in X_{++},
    \end{equation}
    then \(Q^n u\to p\) for every \(u\in X_{++}\).
\end{theorem}
\begin{proof}
 Note that the inequality \eqref{eq:uniform-part-metric-contraction} implies \textup{(P2)}.
    Suppose \(Qq=q\) for some \(q\in X_{++}\setminus\{p\}\).
    Then \textup{(P2)} implies
    \(d_T(q,p)=d_T(Q^{k_0}q,p)<d_T(q,p)\), a contradiction.
    
    Fix \(u\in X_{++}\) and set \(r_n:=d_T(Q^n u,p)\).
    By \textup{(P1)}, \(r_n\downarrow\ell\) for some \(\ell\ge0\), and
    \[
        e^{-r_0}p\le Q^n u\le e^{r_0}p,\qquad n\ge0.
    \]
    If \(\mathcal O_Q(u)\) is precompact, then
    \(K:=\omega_Q(u)\) is nonempty and compact, with
    \(QK=K\) and \(K\subset X_{++}\).
    Continuity of \(d_T\) implies \(d_T(v,p)=\ell\) for every \(v\in K\).
    Since \(Q^{k_0}v\in K\), any \(v\ne p\) would satisfy
    \(\ell=d_T(Q^{k_0}v,p)<d_T(v,p)=\ell\).
    Thus \(K=\{p\}\), and precompactness implies \(Q^n u\to p\).

    If \eqref{eq:uniform-part-metric-contraction} holds, then
    \(r_{n+k_0}\le\sigma(r_n)\).
    Passing to the limit yields \(\ell\le\sigma(\ell)\), so \(\ell=0\).
    Hence \(\left\lVert Q^n u-p\right\rVert_\infty
    \le(e^{r_n}-1)\left\lVert p\right\rVert_\infty\longrightarrow0\).
\end{proof}

For the existence of strongly fixed points, we make comparison between arbitrary interior points.
The following result is a discrete-time counterpart of
\cite[Theorem~2.1]{Zhao2003JDE}.

\begin{proposition}\label{prop:part-metric-fixed-point-existence}
    Let \(Q:X_+\to X_+\) be continuous. Assume that there exists an
    integer \(k_0\ge1\) such that for all \(u,v\in X_{++}\) and
    \(0<\theta<1\), the following properties hold true:
    \begin{enumerate}[label=\textup{(P\arabic*)},start=3]
        \item \(\theta u\le v\le\theta^{-1}u\) implies
        $\theta Qu\le Qv\le\theta^{-1}Qu$;
        \item \(\theta u\le v\le\theta^{-1}u\) implies
        $\theta Q^{k_0}u\ll Q^{k_0}v
            \ll\theta^{-1}Q^{k_0}u$.
    \end{enumerate}
    If  \(\mathcal O_Q(u_0)\) is precompact for some
    \(u_0\in X_+\) and \(\omega_Q(u_0)\subset X_{++}\), 
    then \(Q\) has a unique fixed point \(p\in X_{++}\),
    \(Q(X_{++})\subset X_{++}\), and \textup{(P1)}--\textup{(P2)} hold
    relative to \(p\).
    Moreover, \(Q^n u\to p\) for every \(u\in X_+\) such that
    \(\mathcal O_Q(u)\) is precompact
    and \(Q^{n_0}u\in X_{++}\) for some integer \(n_0\ge0\).
    In particular, \(p\) attracts all points in \(X_{++}\) if every orbit in
    \(X_{++}\) is precompact.
\end{proposition}
\begin{proof}
    Let \(K:=\omega_Q(u_0)\). Then \(K\subset X_{++}\) is nonempty
    and compact, with \(QK=K\).
    Set \(D:=\max_{u,v\in K}d_T(u,v)\).
    If \(D>0\), choose \(u,v\in K\) such that
    \(d_T(Q^{k_0}u,Q^{k_0}v)=D\), using \(Q^{k_0}K=K\).
    By \textup{(P4)} and the definition of \(d_T\),
    \(D<d_T(u,v)\le D\), a contradiction.
    Thus \(K=\{p\}\), and \(QK=K\) implies \(Qp=p\).
    
    For \(u\in X_{++}\setminus\{p\}\), set
    \(\theta:=e^{-d_T(u,p)}\in(0,1)\).
    Then \(\theta p\le u\le\theta^{-1}p\), and \textup{(P3)} implies
    \(\theta p\le Qu\le\theta^{-1}p\).
    Hence \(Qu\gg0\) and \(d_T(Qu,p)\le d_T(u,p)\).
    Condition \textup{(P4)} also implies
    \(d_T(Q^{k_0}u,p)<d_T(u,p)\).
    Together with \(Qp=p\), this proves
    \(Q(X_{++})\subset X_{++}\) and \textup{(P1)}--\textup{(P2)}.
    By \cref{thm:part-metric-relative-attraction},
    \(p\) is the only fixed point in \(X_{++}\), and every
    precompact orbit starting in \(X_{++}\) converges to \(p\).
    If \(u\in X_+\) has a precompact orbit and
    \(Q^{n_0}u\in X_{++}\), then \(Q^{n+n_0}u\to p\),
    and hence \(Q^n u\to p\).
\end{proof}

\begin{remark}
    The orbit assumption in \cref{prop:part-metric-fixed-point-existence}
    holds if \(\mathcal O_Q(u_0)\) is precompact and
    \(Q^n u_0\ge a\) for some \(a\in X_{++}\) and all sufficiently
    large \(n\).

    For the existence alone, let \(Q:X_+\to X_+\) be continuous and assume
    that \(\mathcal O_Q(u_0)\) is precompact with
    \(K:=\omega_Q(u_0)\subset X_{++}\). It suffices that for some
    integer \(k_0\ge1\),
    \[
        d_T(Q^{k_0}u,Q^{k_0}v)<d_T(u,v),
        \qquad u,v\in K,\quad u\ne v.
    \]
    Let \(D:=\max_{u,v\in K}d_T(u,v)\).
    If \(D>0\), choose \(u,v\in K\) with
    \(d_T(Q^{k_0}u,Q^{k_0}v)=D\), using \(Q^{k_0}K=K\).
    Then \(D<d_T(u,v)\le D\), a contradiction.
    Thus \(K=\{p\}\), and \(QK=K\) implies \(Qp=p\).
    If also \(Q(X_{++})\subset X_{++}\) and \textup{(P1)}--\textup{(P2)}
    hold relative to this \(p\), then
    \cref{thm:part-metric-relative-attraction} ensures the uniqueness of fixed point 
    in \(X_{++}\) and the convergence of every precompact orbit in \(X_{++}\)
    to \(p\).
\end{remark}

\begin{remark}
    Condition \textup{(P3)} implies subhomogeneity. Indeed, taking
    \(v=\theta u\), we see that  \(Q(\theta u)\ge\theta Qu\) on \(X_{++}\),
    and continuity extends this inequality to \(X_+\).
    Likewise, \textup{(P4)} implies strong subhomogeneity of
    \(Q^{k_0}\) on \(X_{++}\).
    Conditions \textup{(P1)}--\textup{(P2)} concern only the part metric
    distance to \(p\) and require neither monotonicity nor subhomogeneity, 
    see \cref{ex:nonmonotone-part-metric-attraction} below.
\end{remark}

    \begin{example}[Global convergence without monotonicity or subhomogeneity]
        \label{ex:nonmonotone-part-metric-attraction}
        Let \(\Xi\) be a singleton, so \(X=\mathbb R\), and define
        \(Q0:=0\) and \(Qu:=u^{1/(1+u)}\) for \(u>0\).
        The map \(Q:X_+\to X_+\) is continuous and is neither monotone
        nor subhomogeneous. Its unique strongly positive fixed point
        is \(p=1\), and \(Q^n u\to1\) for every \(u>0\).
    \end{example}
    \begin{proof}
        We have \(Q1=1\) and
        \[
        d_T(Qu,1)=\frac{|\log u|}{1+u}<d_T(u,1),
        \qquad u>0,\quad u\ne1.
        \]
        For \(u>0\), \(Qu\) lies between \(u\) and \(1\).
        Hence the orbit stays in the compact interval
        \([\min\{u,1\},\max\{u,1\}]\).
        Thus, \cref{thm:part-metric-relative-attraction}, with \(k_0=1\),
        proves uniqueness and convergence.
        
        Since \(Q(4)=2^{2/5}>2^{1/3}=Q(8)\), \(Q\) is not monotone.
        Also,
        \(Q(1/8)=2^{-8/3}<2^{-13/5}=\tfrac12Q(1/4)\),
        so \(Q\) is not subhomogeneous.
    \end{proof}
For monotone maps, the subsequent result provides a sufficient
condition for the inequality \eqref{eq:uniform-part-metric-contraction} without
requiring compactness of orbit closures, see
\cite{Takac1990NA,Takac1996NA}.
Related results using compact invariant sets or compact closures
of forward orbits appear in
\cite{Hirsch1994,JiangZhao2005JRAM}. 

\begin{proposition}\label{prop:part-metric-radial-attraction}
    Let \(P:X_{++}\to X_{++}\) be continuous and monotone, and let
    \(p\in X_{++}\) be a fixed point of $P$.  If for every \(0<\theta<1\), there holds
    \begin{equation}\label{eq:radial-strict-comparison}
        P(\theta p)\gg\theta p,
        \qquad
        P(\theta^{-1}p)\ll\theta^{-1}p,
    \end{equation}
    then $P^n u\to p$ in \(X\) for every $u\in X_{++}$.
\end{proposition}
\begin{proof}
    Set
    \[
        \sigma_p(r):=\max\left\{
            d_T(P(e^{-r}p),p),\ d_T(P(e^rp),p)
        \right\},\qquad r\ge0.
    \]
    Continuity of \(P\) implies that \(\sigma_p\) is continuous,
    with \(\sigma_p(0)=0\).
    Monotonicity, \(Pp=p\), and \eqref{eq:radial-strict-comparison}
    imply
    \[
        e^{-r}p\ll P(e^{-r}p)\le p\le P(e^rp)\ll e^rp,
        \qquad r>0,
    \]
    so \(\sigma_p(r)<r\).
    If \(r=d_T(u,p)\), then
    \(P(e^{-r}p)\le Pu\le P(e^rp)\), and hence,
    \(d_T(Pu,p)\le\sigma_p(r)\).
    Now the conclusion follows from
    \cref{thm:part-metric-relative-attraction} with \(Q=P\) and \(k_0=1\).
\end{proof}

\begin{corollary}
    \label{cor:positive-fixed-point-global-attraction}
    Let \(Q:X_{++}\to X_{++}\) be continuous, strongly monotone, and
    strictly subhomogeneous.  If \(Qp=p\) for some \(p\in X_{++}\), then
    \(p\) is the only fixed point in \(X_{++}\), and
    \(Q^n u\to p\) in \(X\) for every \(u\in X_{++}\).
\end{corollary}
\begin{proof}
    Set \(P:=Q^2\). It is continuous and monotone, and is strongly
        subhomogeneous by \cref{lem:square-strong-subhomogeneity}.
        Since \(Pp=p\), for \(0<\theta<1\) we have
        \(P(\theta p)\gg\theta p\) and
        \(p=P(\theta(\theta^{-1}p))\gg\theta P(\theta^{-1}p)\), that is, \eqref{eq:radial-strict-comparison} holds.
        By \cref{prop:part-metric-radial-attraction},
        \(Q^{2n}u=P^n u\to p\).
    Continuity of \(Q\) and \(Qp=p\) imply convergence of the odd iterates. The convergence of every orbit to \(p\) also yields uniqueness.
\end{proof}

\

\noindent
{\bf Declaration of AI Assistance.}
The research problem, main results, and mathematical proofs presented in this paper were developed by the authors. AI assistance provided important suggestions regarding the formulation
of the maximal resolvent concept and helped construct examples.
It also helped improve the language of the manuscript. The authors take full responsibility for the content of the final manuscript.

\

\noindent
{\bf Acknowledgements.}
Zhang's research was supported by NSFC under Grants 12471168 and 12471464, the Natural Science Basic Research Program of Shaanxi (2026JC-YXQN-015), and the Fundamental Research Funds for the Central Universities (GK202602001). Zhao's research was supported in part by the NSERC of
Canada (RGPIN-2025-04963).

\begingroup
\footnotesize
\bibliographystyle{amsplain}
\bibliography{references}
\endgroup

\end{document}